\documentclass[11pt]{article}
\usepackage{ComputabilityPreamble}

\cleartheorem{thm}
\theoremstyle{definition}\newtheorem{thm}{Theorem}[section]

\begin{document}

\newcommand{\Vtx}[1]{{#1}\textsc{-PrdVtx}}
\newcommand{\Edge}[1]{{#1}\textsc{-PrdEdge}}
\newcommand{\PdEnd}[1]{{#1}\textsc{-PrdEnd}}
\newcommand{\End}{\textsc{End}}
\newcommand{\len}{\mathop{\text{len}}}
\newcommand{\together}{\mathrel{{\upharpoonleft}\hspace{-.2em}{\upharpoonright}}}
\newcommand{\against}{\mathrel{{\downharpoonleft}\hspace{-.2em}{\upharpoonright}}}
\newcommand{\diag}{\mathop{\text{Diag}}}
\newcommand{\type}[1]{type-\(\mathcal{#1}\)}
\newcommand{\lmulti}{\underline{\{}}
\newcommand{\rmulti}{\underline{\}}}
\newcommand{\Loop}{\mathop{\text{Loop}}}
\newcommand{\Lens}{\mathop{\text{Lens}}}
\newcommand{\term}[1]{\textbf{#1}}
\newcommand{\gend}{\vec{\mathbb{G}}^{p}}
\newcommand{\gnoend}{\mathbb{G}^{p}}
\newcommand{\gends}{\tilde{\mathbb{G}}^p}

\title{LCL Problems on 2-Regular Borel Forests}
\myheader{Atticus Cull}
\begin{abstract}
  We give a complete classification of LCLs on 2-regular forests from the point of view of Borel combinatorics. We use this to prove a general effectivization result for LCLs on 2-regular forests. Finally, we develop machinery for constructing functions using the Gandy-Harrington topology, and use it to prove dichotomies for a specific class of basic LCLs.
\end{abstract}

\section{Introduction}
Our objects of study in this paper are locally checkable labeling problems (LCLs). These are a class of problems on locally finite graphs whose solutions are finite labelings of the vertices and/or edges which are subject to a set of local constrains on each bounded neighborhood of the graph. This class of problems includes e.g. proper $k$-coloring, maximal independent set, and perfect matching. In this paper, we will focus on the Borel combinatorics of LCLs on 2-regular forests. In the classical setting, LCLs on 2-regular forests are easily understood: the problem of whether an LCL has any solution on a 2-regular forest is decidable, and does not depend on the graph. Moving to the Borel setting, the picture gets more complicated. For instance, there are some nontrivial LCLs such that there exist a Borel graph with no Borel solution. A classic example is that the Schreier graph of an irrational rotation acting on $\mathbb{S}^1$ has no Borel 2-coloring. As such, the study of LCLs within Borel combinatorics has been a rich field of research.

\par
One of our contributions is a classification of LCLs on 2-regular graphs up to a notion of equivalence, $\equiv_\text{acyc}^B$, which says that the set of Borel forests which have a Borel solution is the same for each problem. This is related to previous work by Greb\'ik and Rozh\v{o}n, who also give a classification of LCLs on 2-regular forests in \cite{grebik2021classificationlocalproblemspaths}. Their classification is in terms of worst case complexity classes, and they show that LCLs fall into one of three categories, intuitively corresponding to being trivial, being solvable locally, and requiring a global solution. By comparison, our classification is finer in most cases. On the one hand, all trivial and locally solvable LCLs are $\equiv_\text{acyc}^B$ equivalent. On the other hand, we show that there are a variety of LCLs within their third class of problems. Another important distinction is that in \cite{grebik2021classificationlocalproblemspaths}, they consider oriented 2-regular forests, while we make no assumption of orientability on our graphs. Orientability of a graph is something an LCL may be sensitive to; in its most basic form, the problem of end selection can be captured as an LCL, and in the case of 2-regular forests is equivalent to orientability.

\par 
One way to think about LCLs is that each problem $P$ describes a property that a Borel graph may have --- namely $P$-solvability. This is the direction that Section 2 takes. Firstly, we can put a \textit{solvability order} on the class of LCLs for 2-regular forests, positing that $P \le_{\text{acyc}}^B Q$ if, as properties of 2-regular, Borel forests, Borel $P$-solvability implies Borel $Q$-solvability. As it will turn out, this order imposes a distributive quasilattice structure on the class of LCLs for 2-regular forests. Moreover, the meet and join operations have both concrete realizations, and nice abstract interpretations. Secondly, we define some basic nontrivial LCLs:
\renewcommand{\labelenumi}{(\roman{enumi})}
\begin{enumerate}
  \item $\Vtx{n}$ for $n \ge 2$, which captures a notion of $n$-periodicity within the vertex set.
  \item $\Edge{n}$ for $n \ge 2$, which captures a notion of $n$-periodicity within the edge set.
  \item $\End$ which captures orientability.
  \item $\PdEnd{n}$ for $n \ge 2$, which is the meet of $\Vtx{n}$ and $\End$.
\end{enumerate}
Already the importance of orientability shows up. On an orientable, 2-regular, Borel forest, $\End$ necessarily has a Borel solution, and $\Vtx{n}$, $\Edge{n}$, and $\PdEnd{n}$ become all equivalent to each other for each $n$. Our main classification theorem in Section 2 is the following:
\begin{thm} \label{classification}
  If $P$ is an LCL for 2-regular graphs, then $P$ is $\equiv_\text{acyc}^B$ equivalent to a join of a finite set of LCLs from (i)-(iv).
\end{thm}
In fact, we have a method to determine algorithmically from an LCL $P$ the specific set of basic LCLs whose join is $P$. Moreover, Theorem \ref{classification} also holds in the lightface setting, which we use in Section 3 to prove a $\Delta^1_1$ effectivization result for LCLs on 2-regular forests. We apply the methods of Gandy-Harrington forcing, first used by Harrington to prove an effective version of Silver's Dichotomy. Since then, it has been used extensively to prove various dichotomies in descriptive set theory, such as in \cite{HKLGlimmEffros1990}, \cite{KECHRIS19991}, and \cite{HarringtonMarkerShelah1988}. The same methods also lend themselves towards direct effectivization results, as is covered broadly in \cite{thornton2021delta11effectivizationborelcombinatorics}. The main theorem of the Section 3 is the following:
\begin{thm} \label{main effectivization}
  If $P$ is an LCL for 2-regular graphs, and $G$ is a $\Delta^1_1$, 2-regular, acyclic graph with a Borel solution to $P$, then $G$ has a $\Delta^1_1$ solution to $P$.
\end{thm}

\par
Frequently though, we have derived effectivization results such as Theorem \ref{main effectivization} as the result of a specific flavor of dichotomy involving a ``canonical obstruction object.'' For instance, the (effective) $\mathbb{G}_0$ dichotomy from \cite{KECHRIS19991} states that for any $\Sigma^1_1$ graph $G$, exactly one of two cases holds: either $G$ has a $\Delta^1_1$ proper coloring with $\aleph_0$ many colors, or there is a continuous embedding $\mathbb{G}_0 \to G$. The second case precludes $G$ from having any \textit{Borel} countable proper colorings, hence if $G$ has no $\Delta^1_1$ countable proper colorings then it has no Borel countable proper colorings. Specifically in the context of LCLs, some dichotomies are already known. In our terminology, \cite{Carroy_2021} and \cite{endsII} prove dichotomies for $\Vtx{2}$ and $\End$ respectively, and apply to a wider class of graphs than we consider in this paper. In Section 4, we provide this type of combinatorial dichotomy theorem for $\Vtx{p}$ when $p$ is an odd prime. The outline of this process is as follows. First, we define a natural notion of $p$-homomorphism between 2-regular forests that behaves well with respect to $\Vtx{p}$-solvability. Next, for each odd prime $p$ we will construct two $\Delta^1_1$ graphs $\gend$ and $\gnoend$ which do not have Borel solutions to $\Vtx{p}$. Lastly, we prove the following dichotomy:
\begin{thm} \label{dichotomy}
    Let $p$ be an odd prime. If $G$ is a Borel graph then exactly one of the following holds:
    \begin{enumerate}
        \item $G$ has a Borel solution to $\Vtx{p}$
        \item There is a continuous $p$-homomorphism from one of $\gend$ and $\gnoend$ into $G$
    \end{enumerate} 
\end{thm}
In other words, $\gend$ and $\gnoend$ are a minimal pair with respect to $p$-homomorphism among the class of Borel graphs with no Borel solution to $\Vtx{p}$. Taken together with the aforementioned known dichotomies for $\Vtx{2}$ and $\End$, this provides completes the picture for the basic LCLs on 2-regular forests. However, we were not able to find a compelling general dichotomy statement for an arbitrary LCL.

\subsection{Notation and Conventions}

Fix a Polish space $X$. We will identify graphs with their adjacency relation, so for our purposes a graph on $X$ is an irreflexive, symmetric subset of $X^2$. If $G$ is a graph on $X$, then elements $(x, y) \in G$ will be understood as \term{half-edges} of $G$, while the unordered pair $\{x, y\}$ should be understood as the corresponding edge of $G$. Also of note is that we will allow $V(G) = \{x \mid \exists y ~ (x, y) \in G\}$ to be a strict subset of $X$. We will let $d_G$ denote the graph metric on $V(G)$, allowing $d_G(x, y) = \infty$ when $x$ and $y$ are not connected in $G$. Also, we will let $\sim_G$ denote the connectedness relation, i.e. $x \sim_G y$ if and only if $d_G(x, y) < \infty$. As such, for $x \in V(G)$, we let $[x]_G$ denote the connected component of $x$, and if $A \subseteq V(G)$ then $[A]_G$ will denote the saturation of $A$, i.e. the union of all connected components that $A$ meets. When it is clear from the context which graph is being considered, we will just use $d$, $\sim$, and $[x]$. By effective Lusin-Novikov techniques (See Theorem 4.1 from \cite{thornton2021delta11effectivizationborelcombinatorics}), $d$ and $\sim$ are $\Delta^1_1$ when $G$ is.

\par
We will be working with multisets frequently, so we'll use the following notation to disambiguate between sets and multisets:
\begin{itemize}
    \item For multiset building, we use $\lmulti \cdots \rmulti$
    \item Suppose $A$ and $B$ are sets, and $f: A \to B$ is a function. For a set or multiset $X$, we use $f[[X]]$ to denote the multiset image of $X$ under $f$, i.e. $\lmulti f(x) \mid x \in X \rmulti$.
    \item If $A$ is a set, and $n \in \N$, then we let $[[A]]^n$ denote the multisets of size $n$ whose elements come from $A$.
\end{itemize}

If $A, B \subseteq \N$ then we say $A =^* B$ if $n \in A \leftrightarrow n \in B$ for all sufficiently large $n$. Analogous definitions apply for $\subseteq^*$ and $\supseteq^*$.

\section{Structure of LCLs on 2-regular graphs}
For this paper, we will be using the following definition of an LCL, using the half edge model first defined in \cite{brandt2019automaticspeeduptheoremdistributed}.
\begin{defn}
    Let $\rho \in \mathbb{N}$. A \term{locally checkable labeling problem} (LCL) on $\rho$-regular graphs is a triple $P = (\Sigma, \mathcal{V}, \mathcal{E})$ where
    \begin{itemize}
        \item $\Sigma$ is a finite set (half-edge labelings)
        \item $\mathcal{V} \subseteq \mathcal{P}([[\Sigma]]^\rho)$
        \item $\mathcal{E} \subseteq \mathcal{P}([[\Sigma]]^2)$
    \end{itemize}

    For a vertex $u \in V(G)$, define the \term{half-edge neighborhood of $u$} to be the set of half edges out of $u$
        \[E_G(u) = \{e \in G \mid \pi_0(e) = u\}.\] 
    Given a $\rho$-regular graph $G$, a function $c: G \to \Sigma$ is called \term{$P$-coloring}, or a \term{solution to $P$} if:
    \begin{itemize}
        \item For any $u \in V(G)$, the multiset of the labels of the half-edge neighborhood of $u$ is in $\mathcal{V}$. That is,
            \[c[[E_G(u)]] \in \mathcal{V}\]
        \item For any edge $e = \{x, y\}$ of $G$, the multiset of labels of both half edges of $e$ is in $\mathcal{E}$. That is,
            \[c[[\{(x, y), (y, x)\}]] \in \mathcal{E}.\]
    \end{itemize}
    As it will come up frequently enough, we will define $c_V(v) = c[[E_G(v)]]$ for $v \in V(G)$, and $c_E(\{u, v\}) = c[[\{(x, y), (y, x)\}]]$ for $\{u, v\}$ an edge in $G$.

    \par
    We will define a \term{$P$-coloring error} of a function $c$ to be an edge or vertex that witnesses that $c$ is not a $P$-coloring. So, a function $c$ is a $P$-coloring if and only if $c$ has no $P$-coloring errors. When the LCL $P$ is unambiguous, we may just write coloring error. 
\end{defn}

Hiding in this definition is the nontrivial claim that this definition in fact captures the general notion of a locally solvable problem. Indeed, one could make a seemingly broader definition in terms of valid configurations of $r$-neighborhoods for any fixed $r$, but it turns out this is equivalent to the above definition. We refer to Lemma 2 from \cite{balliu2019distributedcomplexitylocallycheckable} for this discussion.

\begin{prop} \label{monochromatic vertex set}
    Suppose $G$ is a $\Delta^1_1$, $\rho$-regular graph. If $c: G \to \Sigma$ is a $\Delta^1_1$ function to some finite set $\Sigma$, then $c_V: V(G) \to [[\Sigma]]^\rho$ is $\Delta^1_1$. Moreover, this can be relativized, and is true if $\Delta^1_1$ is replaced everywhere above by either $\Delta^1_1(z)$ or Borel.
\end{prop}
\begin{proof}
    Using an effective Lusin-Novikov uniformization, we can define $\Delta^1_1$ functions $f_1, \ldots, f_\rho: V(G) \to V(G)$ so that for each $v \in V(G)$, we have
        \[E_G(v) = \{(v, f_1(v)), \ldots, (v, f_\rho(v))\}.\]
    For some fixed multiset $A \in [[\Sigma]]^\rho$, let $B = \{\overline{\sigma} \in \Sigma^\rho \mid \lmulti \overline{\sigma} \rmulti = A\}$. Then we have
        \[c_V(v) = A \Leftrightarrow (c(v, f_1(v)), \ldots, c(v, f_\rho)) \in B.\]
    This makes it clear that $c_V(v)$ is $\Delta^1_1$. 
\end{proof}

\subsection{Distributive quasilattice structure on $\mathcal{L}_\rho$}
Let $\mathcal{L}_\rho$ be the class of LCLs for $\rho$-regular graphs. Now, we wish to impose a solvability ordering on $\mathcal{L}_\rho$ which roughly says an LCL $P$ is harder to solve than $Q$ if whenever a ``nice'' graph $G$ has a ``nice'' solution to $P$, then $G$ has a ``nice'' solution to $Q$. This loose definition leaves room for interpretation of what is meant by ``nice.'' For the following section, let $\mathcal{G}$ be a class of graphs on Polish spaces such that for any graph $G$ in $\mathcal{G}$, and any $G$-invariant set $A \subseteq V(G)$, the restriction $G \res A$ is also in $\mathcal{G}$. For instance, later on we will take $\mathcal{G}$ to be the class of 2-regular, acyclic graphs. However, the initial definitions apply more broadly, and we hope the foundations we develop might be useful for future explorations.

\par
\begin{defn}
    Fix a real parameter $z$. Define the \term{effective solvability ordering} $\le_{\mathcal{G}}^z$ on $\mathcal{L}_\rho$ by setting $P \le_{\mathcal{G}}^z Q$ if and only if whenever a $\Delta^1_1(z)$, $\rho$-regular graph in $\mathcal{G}$ has a $\Delta^1_1(z)$ $P$-coloring, it also has a $\Delta^1_1(z)$ $Q$-coloring. Similarly, define the \term{Borel solvability ordering} $\le_{\mathcal{G}}^B$ by setting $P \le_{\mathcal{G}}^B Q$ if and only if whenever a Borel, $\rho$-regular graph in $\mathcal{G}$ has a Borel $P$-coloring, it also as a $Q$-coloring.
\end{defn}

\par
In the following lemmas and theorem, we will show that $\mathcal{L}_\rho$ forms a distributive quasilattice under either of these orderings. We'll first define two (rather suggestive) ways of combining LCLs. Let $P_1, P_2 \in \mathcal{L}_\rho$ with $P_i = (\Sigma_i, \mathcal{V}_i, \mathcal{E}_i)$.

\begin{defn}
    Define
    \[P_1 \lor P_2 = (\Sigma_1 \sqcup \Sigma_2, \mathcal{V}_1 \sqcup \mathcal{V}_2, \mathcal{E}_1 \sqcup \mathcal{E}_2)\]
\end{defn}

\begin{defn}
    Given two multisets $A$ and $B$ of the same size, let $\text{Bij}(A, B)$ be the set of bijections between $A$ and $B$. Each element of $\text{Bij}(A, B)$ is a multiset of pairs whose size matches that of $A$ and $B$. Define 
        \[P_1 \land P_2 = \left(\Sigma_1 \times \Sigma_2, \bigcup_{\substack{C \in \mathcal{V}_1 \\ D \in \mathcal{V}_2}} \text{Bij}(C, D), \bigcup_{\substack{C \in \mathcal{E}_1 \\ D \in \mathcal{E}_2}} \text{Bij}(C, D)\right)\]
\end{defn}

\begin{lemma} \label{disjunction def}
    \renewcommand{\labelenumi}{(\roman{enumi})}
    For a $\Delta^1_1(z)$ graph $G$, the following are equivalent:
    \begin{enumerate}
        \item $G$ has a $\Delta^1_1(z)$ $(P_1 \lor P_2)$-coloring.
        \item There exists a partition $V(G) = Y_1 \sqcup Y_2$ into possibly empty, $G$-invariant, $\Delta^1_1(z)$ pieces so that each $G \res Y_i$ has a $\Delta^1_1(z)$ $P_i$-coloring.
        \item There exists a finite cover $V(G) = \bigcup_{i=1}^n Y_i$ by $G$-invariant, $\Delta^1_1(z)$ pieces so that for each $i$, $G \res Y_i$ has either a $\Delta^1_1(z)$ $P_1$-coloring or a $\Delta^1_1(z)$ $P_2$-coloring   
    \end{enumerate}
    It follows that the equivalence is true if $\Delta^1_1(z)$ is replaced by Borel everywhere above.
\end{lemma}
\begin{proof}
  Clear.
\end{proof}

\begin{lemma} \label{conjunction def}
    A $\Delta^1_1(z)$ graph $G$ has a $\Delta^1_1(z)$ $(P_1 \land P_2)$-coloring if and only if $G$ has a $\Delta^1_1(z)$ $P_1$-coloring and a $\Delta^1_1(z)$ $P_2$-coloring. It follows that if $G$ is Borel, then $G$ has a Borel $(P_1 \land P_2)$-coloring if and only if $G$ has a Borel $P_1$-coloring and a Borel $P_2$-coloring.
\end{lemma}

\begin{proof}
  Clear.
\end{proof}

\begin{thm}
    For any $z$, $(\mathcal{L}_\rho, \le^z_{\mathcal{G}})$ is a distributive quasilattice, and $(\mathcal{L}_\rho, \le^B_{\mathcal{G}})$ is a distributive quasilattice. 
\end{thm}
\begin{proof}
    For simplicity, we'll give the proof for $(\mathcal{L}_\rho, \le^B_{\mathcal{G}})$. The proof for $(\mathcal{L}_\rho, \le^z_{\mathcal{G}})$ is identical. We will show that $P \land Q$ and $P \lor Q$ are the greatest lower bound and least upper bound respectively of $P$ and $Q$. Moreover, the operations $\lor$ and $\land$ distribute over each other, up to $\equiv^B_{\mathcal{G}}$.

    \par
    Firstly, it is clear from Lemma \ref{conjunction def} that $P \land Q$ is a greatest lower bound for $P$ and $Q$. Also, $P \lor Q \ge^B_{\mathcal{G}} P, Q$ because a $P$-coloring of a graph $G$ is also a $(P \lor Q)$-coloring of $G$, and the same is true for $Q$. Now, suppose $R \in \mathcal{L}_\rho$ with $R \ge^B_{\mathcal{G}} P, Q$. We want to show $(P \lor Q) \le^B_{\mathcal{G}} R$. By Lemma \ref{disjunction def}, if a Borel graph $G$ has a Borel $(P \lor Q)$-coloring, then $V(G)$ can be partitioned into Borel, $G$-invariant pieces $X, Y$ so that $G \res X$ has a Borel $P$-coloring and $G \res Y$ has a Borel $Q$-coloring. By assumption, $G \res X$ and $G \res Y$ are both in $\mathcal{G}$. So, we may use $R \ge^B_{\mathcal{G}} P, Q$ to get Borel $R$-colorings of both $G \res X$ and $G \res Y$. Taking the union of these two colorings gives a Borel $R$-coloring on all of $G$. It remains to show distributivity
    
    \par\medskip

    \noindent\underline{$P \lor (Q \land R) \le^B_{\mathcal{G}} (P \lor Q) \land (P \lor R)$}:
    \par
    Suppose $G$ has a Borel $(P \lor (Q \land R))$-coloring. Unpacking this with Lemmas \ref{disjunction def} and \ref{conjunction def}, we may partition $V(G)$ into Borel, $G$-invariant pieces $X, Y$ so that $G \res X$ has a Borel $P$-coloring, and $G \res Y$ has both a Borel $Q$-coloring and a Borel $R$-coloring. This same partition shows that $G$ has both a Borel $(P \lor Q)$-coloring and a Borel $(P \lor R)$-coloring. Hence, $G$ has a Borel $((P \lor Q) \land (P \lor R))$-coloring.

    \par\medskip
    \noindent\underline{$(P \lor Q) \land (P \lor R) \le^B_{\mathcal{G}} P \lor (Q \land R)$}:
    \par 
    Suppose $G$ has a Borel $((P \lor Q) \land (P \lor R))$-coloring. Then we can find two Borel, $G$-invariant partitions $V(G) = X_1 \sqcup Y_1 = X_2 \sqcup Y_2$ so that $G \res X_1$ and $G \res X_2$ have Borel $P$-colorings, $G \res Y_1$ has a Borel $Q$-coloring, and $G \res Y_2$ has a Borel $R$-coloring. We can put together the $P$-colorings of $G \res X_1$ and $G \res X_2$ into a Borel $P$-coloring of $G \res (X_1 \cup X_2)$. Also, by restricting the colorings of $G \res Y_1$ and $G \res Y_2$ to $G \res (Y_1 \cap Y_2)$, we see that $G \res (Y_1 \cap Y_2)$ has both a Borel $Q$-coloring and a Borel $R$-coloring. Since $V(G) = (X_1 \cup X_2) \sqcup (Y_1 \cap Y_2)$, this shows $G$ has a Borel $(P \lor (Q \land R))$-coloring.

    \par\medskip
    \noindent\underline{$P \land (Q \lor R) \le^B_{\mathcal{G}} (P \land Q) \lor (P \land R)$}:
    \par
    Suppose $G$ has a Borel $P \land (Q \lor R)$ coloring. Then $G$ ha a $P$-coloring, and there is a Borel, $G$-invariant partition $V(G) = X \sqcup Y$ so that $G \res X$ has a Borel $Q$-coloring and $G \res Y$ has a Borel $R$-coloring. By restriction, $G \res X$ and $G \res Y$ both have a Borel $P$-coloring. Hence, this same partition shows that $G$ has a Borel $((P \land Q) \lor (P \land R))$-coloring.

    \par\medskip
    \noindent\underline{$(P \land Q) \lor (P \land R) \le^B_{\mathcal{G}} P \land (Q \lor R)$}:
    \par 
    Suppose $G$ has a Borel $((P \land Q) \lor (P \land R))$-coloring. Then there is a Borel, $G$-invariant partition $V(G) = X \sqcup Y$ so that $G \res X$ has a both a Borel $P$-coloring, and a Borel $Q$-coloring, and $G \res Y$ has both a Borel $P$-coloring and a Borel $R$-coloring. Putting together both of these $P$-colorings, we get a Borel $P$-coloring of $G$. This partition also shows $G$ has a Borel $(Q \lor R)$-coloring. Hence, $G$ has a Borel $(P \land (Q \lor R))$-coloring.
\end{proof}

The following proposition provides another perspective on what $\equiv^B_\mathcal{G}$ means, and will be relevant for a later lemma.
\begin{prop} \label{transfer coloring errors}
  Suppose $P, Q \in \mathcal{L}_\rho$ with $P \equiv^B_\mathcal{G} Q$ (resp. $P \equiv^z_\mathcal{G} Q$), and $G$ is a Borel (resp. $\Delta^1_1(z)$) graph in $\mathcal{G}$. For any Borel (resp. $\Delta^1_1(z)$) function $f$ on $G$, there exists a Borel (resp. $\Delta^1_1(z)$) function $g$ on $G$ such that the components of $G$ on which $f$ has a $P$-coloring error are the same as the components on which $g$ has a $Q$-coloring error.
\end{prop}

\begin{proof}
  We give the proof for the Borel statement; the proof for $\Delta^1_1(z)$ is identical. As $f$ and $G$ are Borel, so is the following set:
    \[A = \{x \in V(G) \mid \text{there exists a $P$-coloring error of $f$ in $[x]$} \}.\]
  Clearly $A$ is $G$-invariant, and $f \res (G \res A)$ is a $P$-coloring of $G \res A$. Then since $P \equiv^B_\mathcal{G} Q$, we may find a Borel $Q$-coloring $\tilde{g}$ of $G \res A$. Take $h$ to be any Borel function on $G \res (V(G) \setminus A)$ which has $Q$-coloring errors in every component (which is easy by using colors not in $\Sigma_Q$). Then $g = \tilde{g} \cup h$ suffices.
\end{proof}

\subsection{$\diag(P)$, and finite directed graphs}

\begin{defn}
    Let $P = (\Sigma, \mathcal{V}, \mathcal{E}) \in \mathcal{L}_\rho$. We define the \term{diagram} of $P$ to be the directed, bipartite graph $\diag(P)$ consisting of vertices
        \[V(\diag(P)) = \{(S, \sigma) \mid S \in \mathcal{V}, \sigma \in S\} \sqcup \{(S, \sigma) \mid S \in \mathcal{E}, \sigma \in S\}\]
    and directed edges
        \[E(\diag(P)) = \{((S, \sigma), (T, \tau)) \mid \sigma \in (T \setminus \{\tau\}) \land (S \in \mathcal{V} \leftrightarrow T \notin \mathcal{V})\}\]
    We will refer to vertices of $\diag(P)$ as \term{configurations}, and use primarily variations of the symbol $\chi$ to refer to them. We say a set of labels $S$ or a configuration $(S, \sigma)$ is of \term{type-$\mathcal{V}$} if $S \in \mathcal{V}$, and similarly $S$ or $(S, \sigma)$ is of \term{type-$\mathcal{E}$} if $S \in \mathcal{E}$.
\end{defn}

Suppose $G \in \mathcal{G}$, and $c$ is a $P$-coloring of $G$. Then there are two configurations in $\diag(P)$ which we can associate to each half-edge as follows:
    \[\chi_V^c(u, v) = (c_V(u), c(u, v)) \hspace{2cm} \chi^c_E(u, v) = (c_E(\{u, v\}), c(u, v)).\]
These should be thought of as the configuration at $u$ pointing to $\{u, v\}$, and the configuration at $\{u, v\}$ pointing to $u$, respectively. Using these, each directed path $L$ in $G$ induces a walk through the diagram of $P$. Enumerate $L$ as $(v_0, v_1, \ldots, v_n)$. The corresponding walk $W$ in $\diag(P)$ has $2n$ vertices $\chi_0, \ldots, \chi_{2n-1}$ defined as
\begin{align*}
    \chi_{2i} &= \chi^c_V(v_i, v_{i+1}) \text{ for $0 \le i < n$} \\
    \chi_{2i + 1} &= \chi^c_E(v_{i+1}, v_i) \text{ for $0 \le i < n$}
\end{align*}
Our guiding intuition will be that we can understand how $P$-colorings can look based on the combinatorics of $\diag(P)$ via these walks.

\par

\begin{ex} \label{diagram cycle}
    If $P \in \mathcal{L}_2$ then there exists a 2-regular, acyclic graph with a $P$-coloring if and only if $\diag(P)$ contains a cycle.
\end{ex}

\par
Recall that two vertices $u$ and $v$ in a directed graph are said to be \term{strongly connected} if there is directed path from $u$ to $v$, and one from $v$ to $u$. Strong connectedness is an equivalence relation, and we call an equivalence class under strong connectedness a \term{strongly connected component} (SCC). There is an induced directed graph on the set of SCC's of $H$ where we put an edge from $C$ to $D$ if $C \neq D$, and there is some $v \in C$ and $w \in D$ with $(v, w) \in H$. We let $\text{SCC}(H)$ denote this graph. We observe that $\text{SCC}(H)$ is always acyclic - otherwise the union of the components in a cycle would be strongly connected.

\par
\medskip 
For the remainder of this paper, we will now fix $\rho = 2$. For $P \in \mathcal{L}_2$, the structure of $\diag(P)$ is particularly nice. We can define an involution $\overline{\cdot}$ on $\diag(P)$ to be the function whose graph is
    \[\{((\{\sigma, \tau\}, \sigma), (\{\sigma, \tau\}, \tau)) \mid (\{\sigma, \tau\}, \sigma) \in V(\diag(P))\}.\]
In other words, if $S = \{\sigma, \tau\}$, then $\overline{(S, \sigma)} = (S, \tau)$. Note that this involution preserves type, i.e. it takes \type{V} (resp. \type{E}) configurations to \type{V} (resp. \type{E}) configurations.

\par
Now, suppose $(S, \sigma) \to (T, \tau)$ is an edge in $\diag(P)$. Then $T$ must be $\{\sigma, \tau\}$. Then $\overline{(T, \tau)} = (T, \sigma)$. Also, if $S = \{\sigma, \sigma'\}$, then $\overline{(S, \sigma)} = (S, \sigma')$. In particular, $\overline{(T, \tau)} \to \overline{(S, \sigma)}$ is an edge in $\diag(P)$. In other words, this involution is orientation reversing. It follows that this involution lifts to $\text{SCC}(\diag(P))$: if $C$ is an SCC of $\diag(P)$, then we'll let $\overline{C}$ denote $\{\overline{\chi} \mid \chi \in C\}$.

\begin{defn}
    Let $H$ be a finite directed graph. For any two vertices $u, v \in V(H)$, define the set
      \[\Lens(u, v) = \{\len(\pi) \mid \pi \text{ is a path from $u$ to $v$}\}.\]
    The special case $u = v$ will come up often enough that we define
      \[\Loop(v) = \Lens(v, v) = \{\len(\ell) \mid \ell \text{ is a nontrivial loop based at } v\}.\] 
\end{defn}

\begin{prop} \label{lens periodic}
    For any $u, v \in V(H)$, $\text{Lens}(u, v)$ is eventually periodic. That is, there is some $p > 0$ so that for all $n \gg 0$, we have $n \in \text{Loop}(u, v) \leftrightarrow n + p \in \text{Loop}(u, v)$. 
\end{prop}

\begin{proof}[Proof sketch.]
    We may consider $H$ to be an NFA where all edges are labeled with the same label $1$, $u$ is the designated start node, and $v$ is the only accepting state. Then $1^n$ is a string accepted by $H$ if and only if $n \in \text{Loop}(v)$. Hence, identifying $n$ with $1^n$, we have that $\text{Loop}(v)$ is a unary regular language. Every unary regular language is eventually periodic, as the set of eventually periodic languages is closed under the Kleene operations.
\end{proof}

\newpage

\begin{prop} \label{additive periodic}
    If $A \subseteq \N$ is closed under addition, then there is some $p \in \N$ so that $A \subseteq p\N$ and $A =^* p\N$. 
\end{prop}

\begin{proof}
    This is clear given the standard fact that a submonoid $A \subseteq \N$ is cofinite if $\gcd(A) = 1$ (see \cite[Lemma~2.1]{RosalesGarciaSanchez2009}).

\end{proof}

Notice that $\Loop(v)$ is closed under addition because we can compose loops together. So, with Proposition \ref{additive periodic} in mind, we define the \term{looping period} of $v$ to be the unique $p$ so that $\text{Loop}(v) =^* p\N$ and $\Loop(v) \subseteq p\N$.

\begin{prop} \label{loop strong}
    If $v$ and $u$ are strongly connected, then the looping periods of $v$ and $u$ are the same. Hence, we may declare the looping period of a strongly connected set to mean the looping period of its constituent vertices. 
\end{prop}
\begin{proof}
    Let $p_v$ and $p_u$ be the looping periods of $v$ and $u$ respectively. Fix a path $\pi_1$ from $v$ to $u$, and a path $\pi_2$ from $u$ to $v$. Suppose $n \in \Loop(u)$, as witnessed by some loop $\ell$. Then ${\pi_1} ^\frown \ell ^\frown {\pi_2}$ is a loop based at $v$. Hence,
        \[\len(\pi_1) + \len(\pi_2) + n \in \Loop(v).\]
    We can take some $N$ large enough so that $\Loop(v) =^* p_v\N$ and $\Loop(u) =^* p_u\N$ are both witnessed past $N$. Take some $n \in \Loop(u)$ with $n > N$. Then $n + p_u$ is in $\Loop(u)$ as well. Then we also have $\len(\pi_1) + \len(\pi_2) + n$ and $\len(\pi_1) + \len(\pi_2) + n + p_u$ are both in $\Loop(v)$. But since $\Loop(v) = p_v\N$ past $N$, we must have
        \[p_v \div (\len(\pi_1) + \len(\pi_2) + n + p_u) - (\len(\pi_1) + \len(\pi_2) + n) = p_u.\]
    Using the same argument, we can also show $p_u \div p_v$. Hence, $p_u = p_v$. 
\end{proof}

\begin{defn}
    Suppose $\chi \in \diag(P)$. If there is a nontrivial loop containing both $\chi$ and $\overline{\chi}$, then we say $\chi$ is \term{reversible}. Furthermore, we say $\chi$ is \term{stable} if $\chi$ is reversible and
        \[\Lens(\chi, \overline{\chi}) \subseteq \ell_\chi\N\]
    where $\ell_\chi$ is the looping period of $\chi$ in $\diag(P)$.
\end{defn}

Observe that the notion of reversibility respects strong connectedness. That is, if $\chi$ and $\chi'$ are strongly connected and $\chi$ is reversible, then $\chi'$ is reversible. Also, it is worth pointing out that when $\chi \neq \overline{\chi}$, $\chi$ being reversible is equivalent to $\chi$ and $\overline{\chi}$ being strongly connected. However, when $\chi = \overline{\chi}$, reversibility is a stronger notion, as a vertex is technically always strongly equivalent to itself. For our sakes, we are specifically interested in there being a nontrivial directed path from $\chi$ to $\overline{\chi}$, and vice versa. 
\renewcommand{\labelenumi}{(\roman{enumi})}
\begin{lemma} \label{stable equivalence}
    If $\chi$ is reversible, then the following are equivalent:
    \begin{enumerate}
        \item $\chi$ is stable
        \item $\overline{\chi}$ is stable
        \item $\Lens(\chi, \overline{\chi}) \cap \ell_\chi\N \neq \emptyset$.
    \end{enumerate}
\end{lemma}

\begin{proof}
    If we show (i) $\Rightarrow$ (ii) then (ii) $\Rightarrow$ (i) follows by applying the first implication to $\overline{\chi}$. Also, (i) $\Rightarrow$ (iii) is trivial. So, it suffices to show (iii) $\Rightarrow$ (i) and (iii) $\Rightarrow$ (ii).
    
    \par
    Suppose (iii) is true, and let $\pi_1$ be a path from $\chi$ to $\overline{\chi}$ whose length is a multiple of $\ell_\chi$. Let $\pi_2$ be an arbitrary path from $\overline{\chi}$ to $\chi$ (and there exists at least one, since $\chi$ is reversible). Since ${\pi_1}^\frown \pi_2$ is a loop based at $\chi$, we have
        \[\len(\pi_1) + \len(\pi_2) \in \Loop(\chi) \subseteq \ell_\chi\N.\]
    As $\len(\pi_1) \in \ell_\chi \N$, we must have $\len(\pi_2) \in \ell_\chi\N$. Thus, we have shown an arbitrary path from $\overline{\chi}$ to $\chi$ is a multiple of $\ell_\chi$. Since $\chi$ and $\overline{\chi}$ are strongly connected, we have $\ell_\chi = \ell{\overline{\chi}}$. Hence, we have $\Lens(\overline{\chi}, \chi) \subseteq \ell_{\overline{\chi}}\N$. In other words, $\overline{\chi}$ is stable. 
    
    \par
    Now, let $\pi'$ be an arbitrary path from $\chi$ to $\overline{\chi}$. Since ${\pi'}^\frown \pi_2$ is a loop based at $\chi$, we now have $\len(\pi') + \len(\pi_2) \in \ell_\chi \N$. Hence, $\len(\pi') \in \ell_\chi \N$. Thus, we have shown $\Lens(\chi, \overline{\chi}) \subseteq \ell_\chi \N$. 
\end{proof}

\begin{lemma} \label{stable in reversible loop}
    Every directed loop $L$ of reversible vertices in $\diag(P)$ contains a stable configuration.
\end{lemma}

\begin{proof}
    Since $L$ is strongly connected, the looping periods of each $\chi_i$ is the same and positive, so let $\ell$ be this value. Suppose $(\chi', \chi)$ is an edge in $L$. If $\pi$ is a path from $\chi$ to $\overline{\chi}$. Then $\pi' = (\chi', \chi)^\frown \pi^\frown (\overline{\chi}, \overline{\chi'})$ is a path of length 2 more than $\pi$. Hence, we have
        \[\Lens(\chi', \overline{\chi'}) \supseteq 2 + \Lens(\chi, \overline{\chi}).\]
    As $\chi \mapsto \overline{\chi}$ preserves the type of configurations, $\Lens(\chi, \overline{\chi})$ consists of only even lengths. Then we may iteratively apply the above equation to find some $\chi \in L$ such that $\Lens(\chi, \overline{\chi})$ contains a multiple of $\ell$. Then we are done by the previous lemma.
\end{proof}

\begin{prop} \label{stable eventually equal}
    If $\chi$ is stable, then $\Lens(\chi, \overline{\chi}) =^* \ell_\chi \N$ 
\end{prop}
\begin{proof}
    By definition $\Lens(\chi, \overline{\chi}) \subseteq \ell_\chi \N$. Hence, it suffices to show $\Lens(\chi, \overline{\chi}) \supseteq^* \ell_\chi \N$. For any path from $\chi$ to $\overline{\chi}$, we can extend its length by prepending a loop on $\chi$. Hence, for any $n_0 \in \Lens(\chi, \overline{\chi})$ and $m \in \Loop(\chi)$, we also have $n_0 + m \in \Lens(\chi, \overline{\chi})$. Hence, we have
        \[\Lens(\chi, \overline{\chi}) \supseteq n_0 + \Loop(\chi) \supseteq^* n_0 + \ell_\chi\N \supseteq^* \ell_\chi\N.\]
\end{proof}

\subsection{The building blocks of $(\mathcal{L}_2, \le_{\text{acyc}})$}

\par
For the remainder of this paper, we will be concerned with 2-regular, acyclic graphs, and the structure of 2-regular LCLs. For a real parameter $z$, we let $\le^z_{\text{acyc}}$ denote the effective solvability order where $\mathcal{G}$ is the class of acyclic graphs. We now define the basic LCLs that we will later show generate $\mathcal{L}_2$.

\begin{defn} \label{vtx defn}
    Fix $n \ge 2$. Let
    \begin{itemize}
        \item $\Sigma = \{1, 2, \ldots, 2n-2\} \cup \{*\}$.
        \item $\mathcal{V} = \{\lmulti *, *\rmulti\} \cup\{\lmulti 2i - 1, 2i\rmulti \mid 1 \le i < n\}$
        \item $\mathcal{E} = \{\lmulti *, 1\rmulti, \lmulti *, 2n-1\rmulti\} \cup \{\lmulti 2i-2, 2i-1\rmulti \mid 1 < i < n\}$.
    \end{itemize} 
    We define $\Vtx{n} = (\Sigma, \mathcal{V}, \mathcal{E})$. For completeness, we also define $\Vtx{1} = (\{*\}, \{\lmulti *, *\rmulti\}, \{\lmulti *, *\rmulti\})$ and $\Vtx{0} = (\emptyset, \emptyset, \emptyset)$.
\end{defn}

The LCLs $\Vtx{0}$ and $\Vtx{1}$ are very simple insofar as:
\begin{itemize}
    \item The only graph with a $\Vtx{0}$-coloring is the empty graph
    \item For any graph $G$, the constant coloring $c(x, y) = *$ is always a \Vtx{1}-coloring. 
\end{itemize}
So, rather appropriately, \Vtx{0} and \Vtx{1} are the bottom and top element respectively of $\mathcal{L}_2$.

\par
Whether a graph has a solution to $\Vtx{n}$ should not be understood directly by the definition of a $\Vtx{n}$-coloring. Rather, $G$ having a definable solution to $\Vtx{n}$ says that $G$ has some notion of definable $n$-periodicity.

\begin{defn}
    If $G$ is a graph on $X$, then a set $A \subseteq X$ is said to be \term{$n$-periodic} (with respect to $G$) if whenever $a, b \in A$ are in the same $G$-component, $n \div d_G(a, b)$. 
\end{defn}

\begin{prop}
    For $n \ge 2$, the diagram of $\Vtx{n}$ consists of two directed cycles of length $2n$, joined at the configuration $(\lmulti *, *\rmulti, *)$.
\end{prop}
\begin{proof}
    These two cycles are:
        \[{ \color{blue} (\lmulti *, *\rmulti, *) } \to { \color{red} (\{*, 1\}, 1)} \to { \color{blue}(\{1, 2\}, 2)} \to \cdots \to { \color{red} (\{2n - 2, *\}, *)} \to { \color{blue} (\lmulti *, *\rmulti, *)}\]
        \[{ \color{blue} (\lmulti *, *\rmulti, *)} \to { \color{red} (\{*, 2n-2\}, 2n-2)} \to \cdots \to { \color{blue} (\{2, 1\}, 1)} \to { \color{red}(\{1, *\}, *)} \to { \color{blue} (\lmulti *, *\rmulti, *)}.\]
    (For clarity, we've colored \type{V} configurations blue, and \type{E} configurations red).
    It is easy to check that every configuration in $\diag(\Vtx{n})$ is in one of these cycles. Moreover, we can verify that every configuration besides $(\lmulti *, *\rmulti, *)$ has in-degree 1 and out-degree 1. Observe that for each $\sigma \in \Sigma$ there is a unique $S \in \mathcal{V}$ with $\sigma \in S$, and for each $\sigma \in \Sigma \setminus \{*\}$ there is a unique $S \in \mathcal{E}$ with $\sigma \in S$. So, if $(S, \sigma)$ is a configuration besides $(\lmulti *, *\rmulti, *)$, there is a unique $T$ of the opposite type as $S$ such that $\sigma \in T$. Hence, any edge out of $(S, \sigma)$ must be to a configuration in $\diag(P)$ of the form $(T, \tau)$. Moreover, $|T| = 2$, so there is only one possibility for what $\tau$ can be; $\tau$ must be the element of $T$ so that $T = \{\sigma, \tau\}$. Also, $|S| = 2$, so there is a unique other $\sigma' \in \Sigma$ so that $S = \{\sigma', \sigma\}$. Then the only configuration of $\diag(\Vtx{n})$ pointing to $(S, \sigma)$ must be $(T, \sigma')$, where $T$ is the unique element of opposite type as $S$ such that $\sigma' \in T$.

    \par
    Finally, it is easy to verify that all the edges in and out of $(\lmulti *, *\rmulti, *)$ are listed in the above two cycles. 
\end{proof}

\renewcommand{\labelenumi}{(\roman{enumi})}
\begin{lemma} \label{vtx equivalences}
  For $n \ge 1$, and for a 2-regular, acyclic, $\Delta^1_1(z)$ graph $G$, the following are equivalent:
  \begin{enumerate}
    \item There is a $\Delta^1_1(z)$ $\Vtx{n}$-coloring of $G$
    \item There exists a $\Delta^1_1(z)$ maximal $n$-periodic set. 
    \item There exists a $\Delta^1_1(z)$, $n$-periodic set meeting every component of $G$.
  \end{enumerate}
\end{lemma}
\begin{proof}
    We take $z=0$ for simplicity, as the proof relativizes. The case $n=1$ is just the observation that any set is $1$-periodic. Henceforth, assume $n \ge 2$. The implication (ii) $\Rightarrow$ (iii) is obvious. For (iii) $\Rightarrow$ (ii), any $\Delta^1_1$, $n$-periodic set $A$ meeting every component of $G$ may be extended to a maximal $n$-periodic set as follows:
      \[A' = \{v \in V(G) \mid \forall u \sim v [u \in A \to d_G(u, v) \equiv 0 \pmod{n}] \}.\]
    For $(i) \Rightarrow (ii)$, it is pretty clear to see that for a $\Vtx{n}$-coloring $c$ of $G$, the set
      \[\{\{v \in V(G) \mid c_V(v) = \lmulti *, *\rmulti\}\}\]
    is a maximal $n$-periodic subset of $V(G)$. Moreover, if $c$ is $\Delta^1_1$, so is the above set. To finish the proof, we claim that every $\Delta^1_1$ maximal $n$-periodic set is of this form.
    
    \par
    If we start with a maximal $n$-periodic set $A$, and want to define a $\Vtx{n}$-coloring of $G$ such that $c_V(v) = \lmulti *, *\rmulti$ for all $v \in A$, we are left with the choice of how to color in the rest of the half edges between vertices in $A$. For each pair of vertices $(v, v')$ in $A$ which are at distance $n$, there are two ways to color in the path between them, essentially corresponding to the two cycles in $\diag(P)$ --- the labels can either increase or decrease from $v$ to $v'$. Importantly, these decisions are all independent of each other and local. Hence, if $A$ is $\Delta^1_1$, we can define a $\Vtx{n}$ coloring by making arbitrary local decisions for each length $n-1$ path bookended by vertices in $A$.
\end{proof}

\begin{defn} \label{end defn}
    Let \End{} be the LCL $(\{0, 1\}, \{\lmulti 0, 1\rmulti\}, \{\lmulti 0, 1\rmulti\})$
\end{defn}

\renewcommand{\labelenumi}{(\roman{enumi})}

\begin{prop} \label{end equivalences}
    For a $\Delta^1_1(z)$, 2-regular, acyclic graph $G$, the following are equivalent:
    \begin{enumerate}
        \item $G$ has a $\Delta^1_1(z)$ solution to $\End$.
        \item There is a $\Delta^1_1(z)$, \term{consistently oriented} subset $B \subseteq G$ meeting every component of $G$, meaning that if $(u, u')$ and $(v, v')$ are both in $B$ and are in the same component, then they point in the same direction.
        \item There is a $\Delta^1_1(z)$ \term{orientation} of $G$, which is a consistently oriented set $B \subseteq G$ such that for every edge $\{u, v\}$ of $G$, exactly one of $(u, v)$ and $(v, u)$ is in $G$.
        \item There is a $\Delta^1_1(z)$ $\Z$-action $a: V(G) \times \Z \to V(G)$ generating $G$.
        \item There is a $\Delta^1_1(z)$ bijection $T: V(G) \to V(G)$ generating $G$, meaning $G = \text{graph}(T) \cup \text{graph}(T^{-1})$
    \end{enumerate}
\end{prop}
\begin{proof}
    We take $z=0$ for simplicity. The implication (iii) $\Rightarrow$ (ii) is trivial. We show (ii) $\Rightarrow$ (iii) and (i) $\Rightarrow$ (iii) $\Rightarrow$ (iv) $\Rightarrow$ (v) $\Rightarrow$ (i).

    \par
    For (ii) $\Rightarrow$ (iii), suppose $B \subseteq G$ is $\Delta^1_1$, consistently oriented, and meets every component of $G$. We just need to ``complete'' $B$ by taking
        \[B' = \{(u, v) \in G \mid (u, v) \text{ points in the same direction as some element of }B\}.\]
    It is clear that $B'$ is consistently oriented since $B$ is. Since $B$ meets every component, for each edge $\{u, v\}$ in $G$ there will be some element of $B$ pointing in the same direction as either $(u, v)$ or $(v, u)$. Moreover, the quantifier of finding some element of $B$ only needs to be a quantifier over the half edges in the same component as $(u, v)$, so $B'$ is still $\Delta^1_1$.

    \par
    For (i) $ \Rightarrow$ (iii), we claim that if $c$ is a solution to $\End$, then $c$ is the characteristic function of an orientation of $G$. This follows from induction, and the observation that if $u, v, w$ is a path in $G$, then either $c(u, v) = c(v, w) = 1$ and $c(v, u) = c(w, v) = 0$, or the reverse is true, $c(u, v) = c(v, w) = 0$ and $c(v, u) = c(w, v) = 1$.

    \par
    For (iii) $\Rightarrow$ (iv), suppose $B$ is an orientation of $G$. Then $B$ is a directed graph such that if $u, v$ are connected in $G$, either there is a directed path from $u$ to $v$ in $B$, or there is one from $v$ to $u$, but not both ways. Define $A \subseteq V(G) \times \Z \times V(G)$ by
      \[A = \{(u, n, v), (v, -n, u) \mid \text{ there is a directed path from $u$ to $v$ in $B$ of length $n$}\}.\]
    Then $A$ is $\Delta^1_1$ and is the graph of a $\Z$ action generating $G$.

    \par
    For (iv) $\Rightarrow$ (iv), let $a$ be a $\Delta^1_1$ $\Z$-action generating $G$. Then $T(v) = a(v, 1)$ suffices.
    
    \par
    For (v) $\Rightarrow$ (i), let $T$ be a $\Delta^1_1$ bijection generating $G$. Then
        \[c(u, v) = \begin{cases}
            1 & v = T(u)\\
            0 & v = T^{-1}(u)\\
        \end{cases}\]
    is a $\Delta^1_1$ solution to $\End$.
\end{proof}

\begin{defn}
    Suppose $P = (\Sigma, \mathcal{V}, \mathcal{E}) 
    \in \mathcal{L}_2$. Then $(\Sigma, \mathcal{E}, \mathcal{V})$ also defines an LCL, which we will refer to as the \term{dual} of $P$, and denote $\check{P}$. For notation’s sake, we will interchangeably use $\check{P}$ and $P^\vee$ to mean the same thing. 
\end{defn}

\begin{defn}
    For a graph $G$, we define the \term{edge graph} $\check{G}$ to be the graph whose vertices are the edges of $G$, and two vertices $e_1, e_2 \in \check{G}$ are adjacent if they are incident as edges in $G$.
\end{defn}
Observe that if $G$ is 2-regular and acyclic, then $\check{G}$ is 2-regular and acyclic as well. Moreover, if $G$ is $\Delta^1_1$, then $\check{G}$ will also be a $\Delta^1_1$ graph on a $\Delta^1_1$ subset of $[V(G)]^2$.

\begin{prop} \label{dual lcl on edge graph}
    If $P$ is an LCL for 2-regular graphs, and $G$ is a 2-regular, acyclic, $\Delta^1_1(z)$ graph, then $G$ has a $\Delta^1_1(z)$ solution to $P$ if and only if $\check{G}$ has a $\Delta^1_1(z)$ solution to $\check{P}$.
\end{prop}
\begin{proof}
    There is a $\Delta^1_1(z)$ bijection $f$ between the half edges of $G$ and the half edges of $G$ defined by
        \[f(\{u, v\}, \{v, w\}) = (v, w).\]
    If $c$ is a solution to $P$ on $G$ then $c \circ f$ is a solution to $\check{P}$ on $\check{G}$. Similarly, if $c$ is a solution to $\check{P}$ on $\check{G}$ then $c \circ f^{-1}$ is a solution to $P$ on $G$.
\end{proof}

\begin{prop} \label{dual lcl diagram}
    The diagram of $\check{P}$ is identical to that of $P$, except \type{V} configurations are now \type{E}, and vice versa.
\end{prop}
\begin{proof}
    Clear.
\end{proof}

\begin{defn} \label{edge defn}
    For $n \ge 0$ we define $\Edge{n}$ to be $(\Vtx{n})^\vee$.
\end{defn}

Together, definitions \ref{vtx defn}, \ref{end defn}, and \ref{edge defn} define what we will refer to as the basic LCLs. The following propositions describe some of the ways they interact with each other.

\begin{prop} \label{periodic end}
    For each $n \ge 0$, we have
        \[\Vtx{n} \land \textsc{End} \equiv^z_\text{acyc} \Edge{n} \land \textsc{End} \equiv^z_\text{acyc} (\Vtx{n} \land \textsc{End})^\vee.\]
    Then for convenience, we define the LCL
        \[\PdEnd{n} = \Vtx{n} \land \textsc{End}.\]
\end{prop}
\begin{proof}
    Take $z=0$ for simplicity, Firstly, suppose $G$ has a $\Delta^1_1$ solution to $\Vtx{n} \land \End$. By Propositions \ref{vtx equivalences} and \ref{end equivalences}, let $A$ be a $\Delta^1_1$, maximal, $n$-periodic subset of $V(G)$, and let $T$ be a $\Delta^1_1$ bijection generating $G$. Then $A' = \{\{v, T(v)\} \mid v \in A\}$ is a $\Delta^1_1$ maximal $n$-periodic subset of $V(\check{G})$. By Proposition \ref{vtx equivalences} again, $\check{G}$ has a $\Delta^1_1$ solution to $\Vtx{n}$. Hence, by Proposition \ref{dual lcl on edge graph}, $G$ has a $\Delta^1_1$ solution to $\Edge{n}$. Hence, we have
        \[\Vtx{n} \land \textsc{End} \le^0_\text{acyc} \Edge{n} \land \textsc{End}.\]
    It is easy to check that $P \mapsto \check{P}$ distributes over $\land$. Also, it follows from Proposition \ref{dual lcl on edge graph} that dualization preserves $\le^0_\text{acyc}$. Note that we have the literal equality $\check{\End} = \End$. So, dualizing both sides of the above inequality, we get
        \[\Edge{n} \land \textsc{End} \le^0_\text{acyc} \Vtx{n} \land \textsc{End}.\]
    The last equivalence in the statement of the proposition follows from the first equivalence after distributing the dualization over the meet.
\end{proof}

\begin{prop} \label{vtx conjunction}
  If $k \div n$ and then $\Vtx{n} \le^z_\text{acyc} \Vtx{k}$. Moreover, if $n, m$ are relatively prime then $\Vtx{n} \land \Vtx{m} \equiv^z_{\text{acyc}} \Vtx{nm}$.
\end{prop}

\begin{proof}
  The first claim is clearly true because if a set of vertices is $n$-periodic, it is also $k$-periodic for every factor $k$ of $n$. Then, for the second claim, it remains to show that $\Vtx{n} \land \Vtx{m} \le^z_{\text{acyc}} \Vtx{nm}$. It is clear to see that if $n$ and $m$ are relatively prime, and $A$ is a maximal $n$-periodic set, and $B$ is a maximal $m$-periodic set, then $A \cap B$ is a maximal $nm$-periodic set.
\end{proof}

\begin{prop} \label{odd vtx equals edge}
  If $n$ is odd, then $\Vtx{n} \equiv^z_\text{acyc} \Edge{n}$.
\end{prop}
\begin{proof}
  The idea is that for a pair of vertices $x, y$ are an odd distance apart, there is a unique edge in the direct middle of the path from $x$ to $y$. So, if $A$ is a maximal $n$-periodic set, then the edges that are in the direct middle of a pair of distance-$n$ vertices from $A$ defines a maximal $n$-periodic set of edges. Hence, $\Vtx{n} \le^z_\text{acyc} \Edge{n}$. Of course, by duality, we also have $\Edge{n} \le^z_\text{acyc} \Vtx{n}$
\end{proof}

\begin{prop}
  If $n, m \ge 2$ are both even, then $\Vtx{n} \land \Edge{m} \le^z_\text{acyc} \End$.
\end{prop}
\begin{proof}
  From Proposition \ref{vtx conjunction}, we have $\Vtx{n} \land \Edge{m} \le^z_\text{acyc} \Vtx{2} \land \Edge{2}$. Hence, it suffices to show that $\Vtx{2} \land \Edge{2} \le^z_\text{acyc} \End$. Indeed, if $A$ is a maximal 2-periodic set of vertices, and $B$ is a maximal 2-periodic set of edges, then the following defines a consistently oriented set meeting every component of $G$:
    \[\{(x, y) \in G \mid \{x, y\} \in B \land x \in A\}.\] 
\end{proof}

\subsection{Classification}
\par
We now have the tools to show that the LCLs we defined earlier generate all of $\mathcal{L}_2$ under $\land$ and $\lor$, up to equivalence. We re-state the main theorem of the section here: 
\begin{thmn}[\ref{classification}]
  If $P$ is an LCL for 2-regular graphs, then $P$ is $\equiv_\text{acyc}^B$ equivalent to a join of a finite set of LCLs of the form $\Vtx{n}$, $\Edge{n}$, or $\PdEnd{n}$ for $n \ge 1$.
\end{thmn}
\noindent\textit{Remark:}
In light of propositions \ref{vtx conjunction} and \ref{odd vtx equals edge}, we may shrink the generating set of basic LCLs. Let $\mathcal{B}$ be the subset of $\mathcal{L}_2$ consisting of: $\Vtx{n}$ for $n$ a power of a prime; $\Edge{m}$ for $m$ a power of 2; and $\End$. Then $\mathcal{B}$ generates $(\mathcal{L}_2, \le^B_\text{acyc})$ as a quasilattice.

Theorem \ref{classification} follows easily from the next lemma.
\begin{lemma} \label{classification lemma}
  If $P \in \mathcal{L}_2$, then the following decomposition of $P$ holds for any real $z$:
      \[P \equiv^z_\text{acyc} \left(\bigvee_{\substack{\chi \in \diag(P)\\ \chi \text{ stable} \\ \chi \text{ is } \text{type-}\mathcal{V}}} \Vtx{(\tfrac12\ell_\chi)} \right) \lor \left(\bigvee_{\substack{\chi \in \diag(P)\\ \chi \text{ stable} \\ \chi \text{ is } \text{type-}\mathcal{E}}} \Edge{(\tfrac12\ell_\chi)} \right) \lor \left(\bigvee_{\chi \in \diag(P)} \PdEnd{(\tfrac12\ell_\chi)}\right),\]
  where $\ell_\chi$ is the looping period of $\chi$ in $\diag(P)$.
\end{lemma}

\begin{proof}
  Lemmas \ref{stable vertex}, \ref{stable edge}, and \ref{non reversible} together show the $\ge^z_\text{acyc}$ direction of this theorem, while Lemma \ref{decomposition reverse} proves the $\le^z_\text{acyc}$ direction.
\end{proof}

\noindent\textit{Remark:}
  We'd like to emphasize that the $\le^z_\text{acyc}$ direction of this theorem is not a simple reduction that locally takes a solution to $P$ to a solution to the RHS. The proof involves breaking up a $P$-colorable graph $G$ into pieces that have solutions to the disjuncts of the RHS, and showing that the remainder of the graph is $\Delta^1_1(z)$-smooth. Hence, we may construct a solution to any LCL on that remainder piece by making arbitrary choices. But this method is nonlocal --- and by necessity, in the sense that there are examples of 2-regular LCLs $P$ for which we have the above equivalence, but for which the equivalence fails if we ask for continuous reduction. For example, recall that sinkless orientation are end selection are Borel equivalent, but not continuously equivalent.

\begin{defn}
    Let $G$ be a 2-regular, acyclic graph. A set $A \subseteq V(G)$ is said to be \term{bi-infinite} on a component $C$ of $G$ if there exist points in $A$ arbitrarily far in either direction in $C$. 
\end{defn}

\begin{lemma} \label{stable vertex}
    Let $P \in \mathcal{L}_2$, and suppose $\chi \in \diag(P)$ is a stable configuration of \type{V} and looping period $\ell_\chi$. Then
        \[P \ge^z_{\text{acyc}} \Vtx{(\tfrac12\ell_\chi)}\]
\end{lemma}
\begin{proof}
    Take $z=0$ for simplicity. Let $p = \tfrac12\ell_\chi$. Since $\chi$ is stable, there is a nontrivial loop through $\diag(P)$ containing $\chi$ and $\overline{\chi}$. Hence, $p > 0$. Also from the assumption that $\chi$ is stable, and from Lemma \ref{stable equivalence} and Proposition \ref{stable eventually equal} we have
        \[\Loop(\chi) =^* \Lens(\chi, \overline{\chi}) =^* \Lens(\overline{\chi}, \chi) =^* \Loop(\overline{\chi}) =^* \ell_\chi \N. \tag{$*$}\]
    So, there is an $N \in \N$ large enough to witness all these eventual equalities past $N$.
    
    \par
    Now suppose $G$ is a 2-regular, acyclic, $\Delta^1_1$ graph with a $\Delta^1_1$ solution to $\Vtx{p}$. By Proposition \ref{vtx equivalences}, there is a $\Delta^1_1$ maximal $p$-periodic set $A \subseteq V(G)$. We can sparse out $A$ to a $\Delta^1_1$ subset $A' \subseteq A$ such that $d(u, v) \ge N$ for any $u, v \in A'$ in the same component, but $A'$ is still bi-infinite in every component of $G$, using Theorem 4.2 from \cite{KECHRIS19991}.

    \par
    Let $\chi = \{\lmulti \sigma, \tau \rmulti, \sigma\}$. We will build a $\Delta^1_1$ $P$-coloring $c$ of $G$ by first setting $c_V(v) = \lmulti \sigma, \tau \rmulti$ for each $v \in A'$ and then filling in the rest of the coloring locally, similarly to the proof of Proposition \ref{vtx equivalences}. Essentially, we can fill in the coloring between points in $A'$ independently of each other by making arbitrary choices. It remains to verify that any gap between vertices from $A'$ can be filled in at least one way. 
    
    \par
    For each $v \in A'$ there are two choices of how to assign the colors of $v$'s half-edge neighborhood so that $c_V(v) = \lmulti \sigma, \tau \rmulti$ (unless $\sigma = \tau$, but this is not a problem). We may let each $v$ choose how to assign these arbitrarily and independently. Now, suppose $u, v \in A'$ are in the same component with no points in $A'$ between them. Let $u = v_0, v_1, \ldots, v_{n-1}, v_n = v$ enumerate the path between $u$ and $v$. Choosing colors for the half edges in this path corresponds to choosing a walk $\chi_0, \ldots, \chi_{2n}$ through $\diag(P)$. Now, since we are stipulating that $c_V(u)$ and $c_V(v)$ are both $\lmulti \sigma, \tau \rmulti$, this poses constraints on what the start and end of this walk can be. Specifically, if $c(u, v_1) = \sigma$ then we must have $\chi_0 = \chi$, or if $c(u, v_1) = \tau$ then we must have $\chi_0 = \overline{\chi}$. Similarly, we must end the walk with $\chi_{2n}$ being either $\chi$ or $\overline{\chi}$, depending on which neighbor $v$ chose to color $\sigma$. But now observe that since $u, v \in A'$, we have $n = d(u, v) \in p\N$ and $n \ge N$. As $(*)$ is witnessed past $N$, this means $2n$ is in each of $\Loop(\chi), \Lens(\chi, \overline{\chi}), \Lens(\overline{\chi}), \Loop(\overline{\chi})$. But this exactly stipulates that there will always be a walk through $\diag(P)$ of length $2n$ starting and ending with any combination of $\chi, \overline{\chi}$. Hence, it is possible to color the remaining gaps.
\end{proof}

\begin{lemma} \label{stable edge}
    Let $P \in \mathcal{L}_2$, and suppose $\chi \in \diag(P)$ is a stable configuration of \type{E} and looping period $\ell_\chi$. Then
        \[P \ge^z_{\text{acyc}} \Edge{(\tfrac12\ell_\chi)}\]
\end{lemma}
\begin{proof}
    This follows from the previous lemma, the definition of $\Edge{n}$, and Propositions \ref{dual lcl on edge graph} and \ref{dual lcl diagram}.
\end{proof}

\begin{lemma} \label{non reversible}
    Let $P \in \mathcal{L}_2$, and suppose $\chi \in \diag(P)$. If $\ell_\chi$ is the looping period of $C$ in $\diag(P)$, then
        \[P \ge^z_{\text{acyc}} \PdEnd{(\tfrac12\ell_\chi)}.\]
\end{lemma}
\begin{proof}
    Take $z=0$ for simplicity. Let $p = \tfrac12\ell_\chi$. If $p = 0$ then we trivially have $P \ge^0_{\text{acyc}} \Vtx{0} \land \textsc{End}$. So assume $p > 0$. We argue in the case that $\chi$ is \type{V}. Otherwise, if $\chi$ is \type{E} then it is \type{V} in $\diag(\check{P})$. Hence, $\check{P} \ge^0_\text{acyc} \PdEnd{p}$. It follows by Proposition \ref{periodic end} that $P \ge^0_\text{acyc} \PdEnd{p}$.

    \par
    This proof is very similar to that of \ref{stable vertex}. Let $N \in \N$ be large enough witnessing $\Loop(\chi) =^* \ell_\chi \N$. Let $G$ be a 2-regular, acyclic, $\Delta^1_1$ graph with a $\Delta^1_1$ solution to $\Vtx{p} \land \textsc{End}$. Then as in \ref{stable vertex} we can find an $N$-sparse, everywhere bi-infinite, $p$-periodic, $\Delta^1_1$ set $A \subseteq V(G)$. If $\chi = (S, \sigma)$, we again want to color points in $A$ so that $c_V(v) = S$. However, unlike \ref{stable vertex}, we cannot make an independent and arbitrary choice for each $v \in A$, as we have no guarantee that we could fill in the coloring if two nearby points are colored with incompatible orientations. However, since $P \ge^0_{\text{acyc}} \textsc{End}$, we can fix a $\Delta^1_1$ orientation $B$ of $G$, and color the half edge neighborhoods of points in $A$ so that $c_V(v) = S$, and $c(v, u) = \sigma$ when $(v, u) \in B$. Now, when we are filling in the coloring like in \ref{stable vertex}, we are always in the case where we need to find a walk through $\diag(P)$ from $\chi$ to $\chi$. Again, this is always possible for $u, v \in A$, as $A$ is $N$-sparse and $p$-periodic, and $\Loop(\chi) =^* 2p\N$ is witnessed past $N$.
\end{proof}

\begin{lemma} \label{decomposition reverse}
    If $P \in \mathcal{L}_2$, then for any real $z$:
        \[P \le^z_\text{acyc} \left(\bigvee_{\substack{\chi \in \diag(P)\\ \chi \text{ stable} \\ \chi \text{ is } \text{type-}\mathcal{V}}} \Vtx{(\tfrac12\ell_\chi)} \right) \lor \left(\bigvee_{\substack{\chi \in \diag(P)\\ \chi \text{ stable} \\ \chi \text{ is } \text{type-}\mathcal{E}}} \Edge{(\tfrac12\ell_\chi)} \right) \lor \left(\bigvee_{\chi \in \diag(P)} \PdEnd{(\tfrac12\ell_\chi)}\right),\]
    where $\ell_\chi$ is the looping period of $\chi$ in $\diag(P)$.
\end{lemma}
\begin{proof}
    Take $z=0$ for simplicity. Suppose we have a $\Delta^1_1$ graph $G$ with a $\Delta^1_1$ $P$-coloring $c$. For any configuration $\chi \in \diag(P)$, we may loosely speaking look at the set $C_\chi$ of half-edges which $c$ assigns configuration $\chi$. Under certain circumstances, these sets can be nice enough to be partial witnesses to the basic LCLs on some invariant subset of $G$. The nicest thing that can happen is that when $\chi$ is a stable configuration, $C_\chi$ has some periodicity, either in $V(G)$ or in $V(\check{G})$ depending on the type of $\chi$, that we can use to give a solution to either $\Vtx{n}$ or $\Edge{n}$ on $X_\chi = [C_\chi]$. Secondly, we can still extract some structure for a general configuration $\chi$, but we must restrict to a subset of $C_\chi$. Specifically, we can isolate an invariant subset $Y_\chi$ on which $C_\chi$ is consistently oriented. On this subset, we also get some periodicity for free. Hence, we will get a solution to $\PdEnd{n}$ on $Y_\chi$. These pieces reflect the structure of the decomposition in the theorem.
    
    \par
    Finally, we show that we have extracted all the nontrivial structure out of $c$ in the following sense: the remainder of $G$ which does not hit any $X_\chi$ or $Y_\chi$ admits a $\Delta^1_1$ transversal. Hence, we may arbitrarily construct a solution to any LCL on this remaining piece.

    \par
    We will structure the rest of the proof around these circumstances.

    \par\smallskip\noindent\underline{Stable \type{V} configuration:}
    \par
    First suppose $\chi$ is a stable configuration of \type{V}. Let $\chi = (S, \sigma)$, and let $2p$ be the looping period of $\chi$. Since $\chi$ is stable, we must have $p > 0$. Define
        \[C_\chi = \{v \in V(G) \mid c_V(v) = S\}.\]
    We claim $C_\chi$ is $p$-periodic. Then $X_\chi = [C_\chi]$ has a $\Delta^1_1$ solution to $\Vtx{p}$. Suppose $u, v \in C_\chi$ are in the same component. Enumerate the path from $u$ to $v$ as $u = v_0, v_1, \ldots, v_n = v$, and let $v_{n+1}$ be the next vertex after $v$. Since $u, v \in C_\chi$, we must have $\chi^c_V(u), \chi^c_V(v) \in \{\chi, \overline{\chi}\}$. Then the corresponding walk $\chi_{0}, \chi_1, \ldots, \chi_{2n}$ in $\diag(P)$ is a path from one of $\chi$ and $\overline{\chi}$ to one of $\chi$ and $\overline{\chi}$, with any of those four combinations possible. Since $\chi$ is stable, we have $\Loop(\chi)$, $\Lens(\chi, \overline{\chi})$, $\Lens(\overline{\chi}, \chi)$ and $\Loop(\chi)$ are all contained in $2p\N$. It follows that $n \in p\N$, so $p \mid d(u, v)$.

    \par\smallskip\noindent\underline{Stable \type{E} configuration:}
    \par
    Next, suppose $\chi = (S, \sigma)$ is a stable configuration of \type{E} and looping period  $2p$. Then in $\diag(\check{P})$, $\chi$ is a stable configuration of \type{V}. Using the above, $\check{G}$ has a partial $\Delta^1_1$ solution to $\check{P}$. Translating through the dualization, we will have
        \[C_\chi = \{e \in V(\check{G}) \mid c_E(e) = S\}\]
    is $p$-periodic. Hence, $X_\chi = [C_\chi]$ has a partial solution to $\Edge{p}$.

    \par\smallskip\noindent\underline{General configuration:}
    \par
    Now let $\chi$ be arbitrary. First assume $\chi$ is \type{V}. Define
        \[E_\chi = \{(u, v) \in G \mid \chi^c_V(u, v) = \chi\}.\]
    We would like this to be a consistently oriented set, but there is no guarantee that this is true. However, we can just take the part of $E_\chi$ that its consistently oriented. Define
        \begin{align*}
            \tilde{E_\chi} = \{(u, u') \in E_\chi \mid \forall& v, v' \in [u] \\
            & (v, v') \in E_\chi \to (v, v'), (w, w') \text{ point in the same direction}\}
        \end{align*}
    Then by construction, $\tilde{E}_\chi$ is consistently oriented. Moreover, define $A_\chi = \pi_0[\tilde{E}_\chi]$, and $Y_\chi = [A_\chi]$. Since $\tilde{E}_\chi \subseteq G$, its projection is still $\Delta^1_1$, so $A_\chi$ and $Y_\chi$ are both $\Delta^1_1$. Since $\tilde{E}_\chi$ is consistently oriented, $G \res Y_\chi$ has a $\Delta^1_1$ solution to $\End$. Next we will show that $A_\chi$ is $p$-periodic, and hence $G \res Y_\chi$ has a $\Delta^1_1$ solution to $\Vtx{p}$.
    
    \par
    Suppose $u, v \in A_\chi$ are in the same component. Then there are $u', v'$ so that $(u, u'), (v, v') \in \tilde{E}_\chi$. By definition, these half edges must point in the same direction. Then exactly one of $u', v'$ is between $u$ and $v$. Without loss of generality, assume it is $u'$. Let $L = v_0, v_1, \ldots, v_n, v_{n+1}$ be the directed path from $u$ to $v'$. So, $(u, u') = (v_0, v_1)$ and $(v, v') = (v_n, v_{n+1})$. Consider the corresponding walk $W = \chi_0, \ldots, \chi_{2n + 1}$. Since we have $(v_0, v_1) = (u, u') \in B_\chi$ and $(v_n, v_{n+1}) = (v, v') \in B_\chi$, it follows that $\chi_0 = \chi = \chi_{2n}$. Hence, omitting the last configuration $\chi_{2n+1}$, we see that $W$ is a walk from $\chi$ to itself of length $2n$. Hence, $2n \in \Loop(\chi) \subseteq 2p\N$, and so $p \mid n = d(u, v)$.

    \par\smallskip
    On the other hand, suppose $\chi$ were \type{E}. Then we can instead define
        \[E_\chi = \{(u, v) \in G \mid \chi^c_E(u, v) = \chi\}.\]
    From here, the rest of the argument is the analogous to the \type{V} case.

    \par\smallskip\noindent\underline{Remainder piece}
    \par
    Finally, we want to show that the remainder $R = V(G) \setminus \left(\bigcup_{\text{$\chi$ stable}} X_\chi \cup \bigcup_{\chi} Y_\chi\right)$ admits a $\Delta^1_1$ transversal. Fix a component $Z \subseteq R$. Fix one identification of $Z$ as $(v_{n})_{n \in \Z}$, and consider the infinite walk $W$ through $\diag(P)$ defined by
    \begin{align*}
        \chi_{2i} &= \chi^c_V(v_{i}, v_{i+1})\\
        \chi_{2i + 1} &= \chi^c_E(v_{i+1}, v_i).
    \end{align*}
    
    Firstly, $W$ cannot contain any stable configurations, otherwise $Z$ would be contained in the corresponding $X_\chi$. Secondly, for each $\chi \in W$, we must also have $\overline{\chi} \in W$. Otherwise, $Z$ would be contained in $Y_\chi$.
    
    \par
    Now, we claim that $W$ cannot be contained in a single SCC $C$ of $\diag(P)$. If it were, then due to the second consideration mentioned in the previous paragraph, we would have $C = \overline{C}$, and each $\chi \in C$ is reversible. Now, $W$ is infinite and $C$ is finite, so $W$ must traverse through a cycle of $C$. But then by Lemma \ref{stable in reversible loop}, $W$ would contain a stable configuration. Thus, $W$ must contain configurations from multiple different SCCs of $\diag(P)$. However, $\text{SCC}(\diag(P))$ is acyclic, so $W$ can only move between different SCC's of $\diag(P)$ a finite number of times. This motivates the following definition: a vertex $v$ with neighbors $u_0, u_1$ is called a \term{transition vertex} if $\chi^c_V(u_0, v)$ and $\chi^c_V(v, u_1)$ are in different SCCs of $\diag(P)$, or if $\chi^c_V(u_1, v)$ and $\chi^s_V(v, u_0)$ are in different SCCs. Note the symmetry in this definition, so the choice of which neighbor is $u_0$ and which is $u_1$ does not matter.
    
    \par 
    Since $W$ contains configurations from different SCCs, there is some $i$ so that $\chi_i$ and $\chi_{i+1}$ are in different SCCs of $\diag(P)$. If $i$ is even, then let $j = i/2$. In this case $\chi^c_V(v_j, v_{j+1}) = \chi_{i}$ and $\chi^c_V(v_{j+1}, v_{j+2}) = \chi_{i+2}$ are in different SCCs, so $v_{j+1}$ is a transition vertex. On the other hand if $i$ is odd, let $j = i+1$. Then $\chi^c_V(v_{j-1}, v_j) = \chi_{i-1}$ and $\chi^c_V(v_j, v_{j+1}) = \chi_{i+1}$ are in different SCCs, so $v_j$ is a transition vertex. Thus, $Z$ contains at least one transition vertex. On the other hand, $Z$ cannot contain infinitely many transition vertices, otherwise $W$ would induce an infinite path through $\text{SCC}(\diag(P))$, even though $\text{SCC}(\diag(P))$ is a finite, acyclic graph.

    \par
    Thus, the set of transition vertices finitely meets every component in $R$. It is easy to construct a $\Delta^1_1$ transversal from here.
\end{proof}

\section{Effectivization}

Recall, our goal for this section is the following theorem:

\begin{thmn}[\ref{main effectivization}]
  If $P \in \mathcal{L}_2$, and $G$ is a $\Delta^1_1$, 2-regular, acyclic graph with a Borel solution to $P$, then $G$ has a $\Delta^1_1$ solution to $P$.
\end{thmn}

One nice corollary is that there is no distinction between $\le_\text{acyc}^z$ and $\le_\text{acyc}^B$.
\begin{cor}
  For any real parameter $z$, the lattices $(\mathcal{L}_2, \le_{\text{acyc}}^z)$ and $(\mathcal{L}_2, \le_{\text{acyc}}^B)$ are the same.
\end{cor}
\begin{proof}
  We start with the direction that does not require our results. We invoke the following fact, which is an application of Theorem 4.1 from \cite{chen2018structurableequivalencerelations}:
  \par
  \smallskip
  \noindent \textbf{Fact:} For any nontrivial LCL $P$, there exists a 2-regular, acyclic, $\Delta^1_1$ graph $G^\infty_P$ with a $\Delta^1_1$ solution to $P$ which is universal among 2-regular, acyclic, Borel graphs with a Borel solution to $P$.
  
  \par
  That is, any 2-regular, acyclic, Borel graph $H$ with a Borel solution to $P$ embeds via a Borel map into $G^\infty_P$. It follows from this that $P \le_{\text{acyc}}^B Q$ if and only if $G^\infty_P$ has a Borel solution to $Q$. But if $P \le_{\text{acyc}}^z Q$ then $G^\infty_P$ must have a $\Delta^1_1(z)$ solution to $Q$. Thus, $P \le_{\text{acyc}}^z Q$ implies $P \le_{\text{acyc}}^B Q$.

  \par
  On the other hand, suppose $P \le_{\text{acyc}}^B Q$. Let $G$ be a $\Delta^1_1(z)$, 2-regular, acyclic graph with a $\Delta^1_1(z)$ solution to $P$. In particular, $G$ has a Borel solution to $P$, so it must have a Borel solution to $Q$. By relativizing Theorem \ref{main effectivization}, it follows that $G$ has a $\Delta^1_1(z)$ solution to $Q$. Thus, we have $P \le_{\text{acyc}}^z Q$.

\end{proof}

Our approach will be to prove a strengthening of the theorem, Lemma \ref{main inductive}, that lends itself more easily to a structural induction on $(\mathcal{L}_2, \le_\text{acyc}^z)$ which Theorem \ref{classification} enables. The following discussion introduces the objects relevant to Lemma \ref{main inductive}.

\par
Let $P \in \mathcal{L}_2$, and suppose $G$ is a $\Delta^1_1$, 2-regular, acyclic graph. Define the property $\Phi_P[G]$ on subsets of $G$ as:
  \[X \in \Phi_P[G] \Leftrightarrow \text{$X$ is $\Delta^1_1$, $G$-invariant, and $G \res X$ has a $\Delta^1_1$ solution to $P$}.\]
We define the \term{kernel of $P$ in $G$} to be the following set:
  \[K_P(G) = G \setminus \bigcup \Phi_P[G].\]
The set
  \begin{align*}
    F = \{(x, n) \mid n& \text{ is an effective Borel code for a $\Delta_1^1$ partial solution to $P$}\\
    &\text{whose domain is $G$-invariant and contains $x$}\}
  \end{align*}
is $\Pi^1_1$. For one, that implies $K_P(G)$ is $\Sigma^1_1$, as we have
  \[K_P(G) = \{x \in G \mid \forall n \in \omega ~ (x, n) \notin F\}.\]
Also, we get the following proposition, [see Theorem 2.1 from \cite{thornton2021delta11effectivizationborelcombinatorics}]:
\begin{prop} \label{kernel empty}
  If $A \subseteq G$ is $\Delta^1_1$, $G$ invariant, and $K_P(G) \cap A = \emptyset$ then $A$ has a $\Delta^1_1$ solution to $P$. In particular, if $K_P(G) = \emptyset$ then $G$ has a $\Delta^1_1$ solution to $P$ 
\end{prop}

The interesting behavior happens when $K_P(G)$ is nonempty. In particular, since $K_P(G)$ is $\Sigma^1_1$ we can use it as a forcing condition in the Gandy-Harrington forcing. For this section, we will let $\mathbb{P}$ denote the Gandy-Harrington forcing on $G$, meaning that conditions in $\mathbb{P}$ are nonempty $\Sigma^1_1$ sets of half-edges in $G$. Note the distinction between this and the forcing for $V(G)$. As is typical with Gandy-Harrington forcing, we will also care about the forcing on $G^2$, which we will denote $\mathbb{P}_2$. The standard fact that relates these is that if $A \in \mathbb{P}_2$, and $x$ is a $\mathbb{P}_2$-generic below $A$, then $\pi_0(x)$ is a $\mathbb{P}$-generic below $\pi_0[A]$ (see for instance \cite{HarringtonMarkerShelah1988}).

\begin{prop} \label{lattice kernels} For $P, Q \in \mathcal{L}_2$ and $G$ a $\Delta^1_1$, 2-regular, acyclic graph:
  \begin{enumerate}
    \item If $P \le_{\text{acyc}}^0 Q$ then $K_P(G) \supseteq K_Q(G)$
    \item $K_{P \lor Q}(G) = K_P(G) \cap K_Q(G)$
    \item $K_{P \land Q}(G) = K_P(G) \cup K_Q(G)$
    \item If $G' \subseteq G$ is a $G$-invariant, $\Delta^1_1$ subgraph, then $K_P(G') = K_P(G) \cap G'$.
  \end{enumerate}
\end{prop}
\begin{proof}
  For (i), $P \le_{\text{acyc}}^0 Q$ implies $\Phi_P[G] \subseteq \Phi_Q[G]$, which implies $K_P(G) \supseteq K_Q(G)$. For (ii), we have that $D \in \Phi_{P \lor Q}[G]$ if and only if $D$ can be broken up as the union of $\Delta^1_1$, invariant sets $D_0, D_1$ such that $D_0$ has a $\Delta^1_1$ $P$-coloring, and $D_1$ has a $\Delta^1_1$ $Q$-coloring. That is,
    \[\Phi_{P \lor Q}[G] = \{D_0 \cup D_1 \mid D_0 \in \Phi_P[G], D_1 \in \Phi_Q[G]\}.\]
  Taking unions, we get
    \[G \setminus K_{P \lor Q}(G) = (G \setminus K_P(G)) \cup (G \setminus K_Q(G)).\]
  As for (iii), we analogously have
    \[\Phi_{P \land Q} = \{D_0 \cap D_1 \mid D_0 \in \Phi_P[G], D_1 \in \Phi_Q[G]\}.\]
  Taking the unions on both sets demonstrates
    \[G \setminus K_{P \land Q}(G) = (G \setminus K_P(G)) \cap (G \setminus K_Q(G)).\]
  For (iv), it is equivalent to show $G' \setminus K_P(G') = G' \cap (G \setminus K_P(G))$. We can verify that
    \[\Phi_P[G'] = \{G' \cap D \mid D \in \Phi_P(G)\},\]
  and by taking the unions on both sides we are done.
\end{proof}

\begin{lemma} \label{main inductive}
  Suppose $P \in \mathcal{L}_2$, and $G$ is a $\Delta^1_1$, 2-regular, acyclic graph with no $\Delta^1_1$ solution to $P$. Suppose $c$ is a Borel function on $G$. Then
    \[K_P(G) \Vdash_{\mathbb{P}} \text{there exists a $P$-coloring error of $c$ in the same $G$ component as $\dot{x}$},\]
  where $\dot{x}$ is a generic half edge.
\end{lemma}

\begin{proof}
Let $\mathcal{B}$ be the set of LCLs defined in the remark after Theorem \ref{classification}. Let $\mathcal{L}_2'$ denote the subset of $\mathcal{L}_2$ which is generated by $\mathcal{B}$, under $\lor, \land$, but \underline{not} up to equivalence. Lemmas \ref{base case vtx}, \ref{base case edge}, and \ref{base case end} establish that Lemma \ref{main inductive} holds for $P$ of the form $\Vtx{n}$, $\Edge{n}$, or $\End$, and Lemmas \ref{inductive disjunction} and \ref{inductive conjunction} establish that the LCLs for which Lemma \ref{main inductive} holds is closed under $\lor$ and $\land$. Thus, Lemma \ref{main inductive} holds for all $P \in \mathcal{L}_2'$.

\par
Now, let $P$ be any arbitrary LCL in $\mathcal{L}_2$. Let $G$ and $c$ be as in the statement of the lemma. A consequence of Lemma \ref{classification lemma} is that there exists a $P' \in \mathcal{L}_2'$ such that $P \equiv_\text{acyc}^0 P'$ and $P \equiv_\text{acyc}^B P'$. By Proposition \ref{transfer coloring errors}, there exists a Borel function $c'$ on $G$ that has $P'$-coloring errors in the same components that $c$ does. Since the lemma holds for $P'$, we have that $K_{P'}(G)$ forces a $P'$-coloring error of $c'$ in the generic component. But since $P \equiv_\text{acyc}^0 P'$, we have that $K_{P'}(G) = K_P(G)$ by Proposition \ref{lattice kernels} (i). Then since $c'$ has $P'$-coloring errors on the same subset of components that $c$ has $P$-coloring errors, we get that $K_P(G)$ forces a $P$-coloring error of $c$ in the generic component.
\end{proof}

\begin{proof}[proof. of Theorem \ref{main effectivization}]
  The existence of a coloring error of the interpretation of the Borel code of $c$ is absolute between $\mathbb{P}$ generic extensions. That means if one is forced to exist then $c$ cannot be a $P$-coloring. Therefore, Lemma \ref{main inductive} implies Theorem \ref{main effectivization}.
\end{proof}

It remains to prove the lemmas used in Lemma \ref{main inductive}.
\newpage

\begin{lemma} \label{base case vtx}
  Let $P$ be of the form $\Vtx{n}$ for some $n \ge 0$. Then Lemma \ref{main inductive} holds for $P$.
\end{lemma}

\begin{proof}
  First, we observe that this statement becomes trivial when $n = 0, 1$. In the former case, every vertex or edge is a coloring error for any coloring of $\Vtx{0}$. In the latter case, the lemma is vacuously true, as every graph has a solution to $\Vtx{1}$. So, henceforth we will assume $n \ge 2$.

  \par 
  Let $K_n(G)$ denote $K_{\Vtx{n}}(G)$. Let $G$ be a 2-regular, acyclic graph such that $K_n(G) \neq \emptyset$. Recall that the colors of $\Vtx{n}$ are $\Sigma = \{*\} \cup \{1, \ldots, 2n - 2\}$.

  \par
  \underline{Claim:} For each $\sigma \in \Sigma$, there exists a $\Delta^1_1$ function $f_\sigma : G \to V(G)$ such that if $c$ is an $\Vtx{n}$ coloring of $G$ locally on some component $C$, then whenever $c(e) = \sigma$ for $e \in C$, we have $c_V(f_\sigma(e)) = \lmulti *, * \rmulti$.
  
  \par
  If $\sigma = *$, we may take $f_*(e) = \pi_0(e)$. If $\sigma = 2k - 1$, let $f_\sigma$ be the function that takes $e$ to the vertex at distance $k$ from $\pi_1(e)$ in the direction opposite than that which $e$ points. Lastly, if $\sigma = 2k$, let $f_\sigma$ be the function that takes $e$ to the vertex at distance $k$ from $\pi_0(e)$ in the same direction as that which $e$ points. These work because locally any $P$-coloring must look like a path with half edges labeled by $*, 1, 2, \ldots, 2n - 2, *$. 

  \par
  Suppose that the lemma is false for $\Vtx{n}$. Then there is a Borel function $c$ on $G$ and a condition $A_0 \subseteq K_n(G)$ which forces that there are no coloring errors of $c$ in the generic component. In particular, $A_0  \Vdash_{\mathbb{P}} \forall y \in [\dot{x}] ~ c(y) \in \Sigma$. Then there is some $\sigma_0 \in \Sigma$ and $A_1 \subseteq A_0$ so that
    \[A_1 \Vdash_{\mathbb{P}} c(\dot{x}) = \sigma_0.\]
  Hence,
    \[A_1 \Vdash_{\mathbb{P}} c_V(f_{\sigma_0}(\dot{x})) = \lmulti*, *\rmulti.\]
  Consider the set
    \[C = f_{\sigma_0}[A].\]
  We claim $C$ is $n$-periodic. Otherwise, $B = \{(x, y) \in {A_1}^2 \mid x \sim_G y, d_G(f_{\sigma_0}(x), f_{\sigma_0}(y)) \not\equiv 0 \pmod{n}\}$ is a $\mathbb{P}_2$ condition, and we would have 
    \[B \Vdash_{\mathbb{P}_2} c_V(f_{\sigma_0}(\dot{x})) = c_V(f_{\sigma_0}(\dot{y})) = \lmulti*, *\rmulti \land n \ndiv d_G(f_{\sigma_0}(\dot{x}), f_{\sigma_0}(\dot{y})).\]
  Hence, in a generic extension below $B$, there must be a coloring error in the same component as $\dot{x}$ (and $\dot{y}$), as any two vertices in the same component both colored by $\lmulti*, *\rmulti$ must be a multiple of $n$ distance apart. At the same time, $\dot{x}$ is $\mathbb{P}$-generic below $\pi_0[B]$. This is an issue, as $\pi_0[B] \subseteq A_0$, although $A_0$ forces that there cannot be any coloring errors in the same component as $\dot{x}$. Hence, we have a contradiction.

  \par
  Now, if $C$ is $n$-periodic, then by reflection we may find a $\Delta^1_1$ superset $D \supseteq C$ which is $n$-periodic. Hence, on the saturation of $D$ we may define a $\Delta^1_1$ $\Vtx{n}$-coloring on $D$. But then $D \subseteq G \setminus K_n(G)$, which is impossible, as $D \supseteq C$ and $C$ is a nonempty subset of $K_n(G)$.
\end{proof}

\begin{lemma} \label{base case edge}
  If Lemma \ref{main inductive} holds for $P$, then it holds for $\check{P}$. In particular, from the previous lemma, Lemma \ref{main inductive} holds for $P$ of the form $\Edge{n}$ for $n \ge 0$.
\end{lemma}
\begin{proof}
  One can identify the half edges of $G$ with the half edges of $\check{G}$ in the same way that is done in the proof of Proposition \ref{dual lcl on edge graph}. In doing so we get that $K_P(G) = K_{\check{P}}(\check{G})$, and that a function on $\check{G}$ will have $P$-coloring errors in exactly the same places that it has $\check{P}$-coloring errors when considered as a function on $G$. Hence, Lemma \ref{main inductive} holds for $\check{P}$ on a graph $G$ by applying Lemma \ref{main inductive} for $P$ on $\check{G}$. 
\end{proof}

\newpage
\begin{lemma} \label{base case end}
  Lemma \ref{main inductive} holds for $\End$.
\end{lemma}
\begin{proof}
  Recall that the colors of $\End$ are $\Sigma = \{0, 1\}$. Moreover, $c : G \to \Sigma$ is an $\End$-coloring if and only if for any two half edges $x, x'$ in the same component, $c(x) = c(x')$ if and only if $x$ and $x'$ point in the same direction. Again, assume to the contrary we have a $\Delta^1_1$ graph $G$ such that $K_\End(G) \neq \emptyset$, a Borel function $c$ on $G$, and a condition $A_0 \subseteq K_\End(G)$ which forces no coloring errors in the generic component. Again, we must have $A_0 \Vdash_{\mathbb{P}} \forall y \in [\dot{x}] ~ c(y) \in \Sigma$, so there is a $\sigma_0 \in \Sigma$ and a condition $A_1 \subseteq A_0$ such that
    \[A_1 \Vdash_{\mathbb{P}} c(\dot{x}) = \sigma_0.\]
  If $A_1$ is not consistently oriented, the set
    \[B = \{(x, y) \in {A_1}^2 \mid x \sim_G y \land x, y \text{ point in opposite directions}\}\]
  would be a $\mathbb{P}_2$ condition such that
    \[B \Vdash_{\mathbb{P}_2} \dot{x}, \dot{y} \text{ point in opposite directions and } c(\dot{x}) = c(\dot{y}) = \sigma_0.\]
  This would force a coloring error in the same component as $\dot{x}$ for some $\mathbb{P}_2$-generic $(\dot{x}, \dot{y})$ below $B$. However, $\dot{x}$ is then a $\mathbb{P}$-generic below $\pi_0[B] \subseteq A_0$, which forces there to be no coloring errors in the same component as $\dot{x}$. Hence, we have a contradiction.

  \par 
  On the other hand, if $A_1$ is consistently oriented, then by reflection there is a $\Delta^1_1$ superset of $A_1$ which is consistently oriented. But such a set would have a $\Delta^1_1$ solution to $\End$ on its saturation, and hence be disjoint from $K_\End(G)$. This again contradicts containing $A_1$, which is a nonempty subset of $K_\End(G)$.
\end{proof}

\begin{lemma} \label{inductive disjunction}
  If Lemma \ref{main inductive} holds for $P_1$ and $P_2$, then it holds for $P_1 \lor P_2$.
\end{lemma}
\begin{proof}
  As per the usual setup, suppose $G$ is a $\Delta^1_1$, 2-regular, acyclic graph such that $K_{P_1 \lor P_2}(G) \neq \emptyset$ and $c$ is a Borel function on $G$. Take $A \subseteq K_{P_1 \lor P_2}(G)$ to be an arbitrary condition below $K_{P_1 \lor P_2}(G)$. We will show there is an $A' \subseteq A$ such that $A'$ forces a $(P_1 \lor P_2)$-coloring error of $c$ in the generic component.
  
  \par
  Firstly, we may assume
    \[A \Vdash_{\mathbb{P}} c(\dot{x}) \in \Sigma_{P_1} \cup \Sigma_{P_2}. \tag{$*$}\]
  Otherwise, there is an $A' \subseteq A$ which forces $c(\dot{x})\notin \Sigma_{P_2} \cup \Sigma_{P_2}$. Of course, any half edge which does not use the colors of $P_1 \lor P_2$ is a coloring error. Hence, $A'$ forces a $(P_1 \lor P_2)$-coloring error in the generic component.
  \par
  It follows from $(*)$ that there is an $i_0 \in \{1, 2\}$ and a condition $A_0 \subseteq A$ such that
    \[A_0 \Vdash_{\mathbb{P}} c(\dot{x}) \in \Sigma_{P_{i_0}}.\]
  We would be done if there were an $A' \subseteq A_0$ such that $A' \Vdash_{\mathbb{P}} \exists y  \in [\dot{x}] ~ c(y) \notin \Sigma_{P_{i_0}}$, since any component with colors from both $\Sigma_{P_1}$ and $\Sigma_{P_2}$ must have a $(P_1 \lor P_2)$-coloring error. So, we may assume there are no such conditions, in which case
    \[A_0 \Vdash_{\mathbb{P}} \forall y \in [\dot{x}] ~ c(y) \in \Sigma_{P_{i_0}}. \tag{$**$}\]
  By Proposition \ref{lattice kernels}, we have $K_{P_{i_0}}(G) \supseteq K_{P_1 \lor P_2}(G) \supseteq A_0$. Therefore by the inductive hypothesis, $A_0$ forces a $P_{i_0}$-coloring error in the generic $G$-component. But because of $(**)$, a $P_{i_0}$-coloring error of $c$ forced below $A_0$ is also a forced $(P_1 \lor P_2)$-coloring error of $c$. Thus, we may take $A' = A_0$. 
\end{proof}

\newpage
\begin{lemma} \label{inductive conjunction}
  If Lemma \ref{main inductive} holds for $P_1$ and $P_2$, then it holds for $P_1 \land P_2$.
\end{lemma}
\begin{proof}
  As per the usual setup, suppose $G$ is a $\Delta^1_1$, 2-regular, acyclic graph such that $K_{P_1 \land P_2}(G)$ is nonempty, and $c$ is a Borel function on $G$. Suppose $A$ is an arbitrary condition below $K_{P_1 \land P_2}$. We will show there is an $A' \le A$ which forces a $(P_1 \land P_2)$-coloring error in the generic component. By Proposition \ref{lattice kernels}, we have $K_{P_1 \land P_2}(G) = K_{P_1}(G) \cup K_{P_2}(G)$. So, if $A \subseteq K_{P_1 \land P_2}(G)$ is nonempty, there is some $i_0 \in \{1, 2\}$ so that $A \cap K_{P_{i_0}}(G)$ is nonempty. Similar to before, we are done if $A$ does not force $c$ to take values in $\Sigma_{P_1 \land P_2}$ on the generic component. Hence, if we define  
    \[c'(x) = \begin{cases}
      \pi_{i_0}(x) & c(x) \in \Sigma_{P_1 \land P_2}\\
      c(x) & c(x) \notin \Sigma_{P_1 \land P_2},
    \end{cases},\]
    then we may assume $A \Vdash_{\mathbb{P}} \forall y \in [\dot{x}] ~ c'(y) \in \Sigma_{P_{i_0}}$. By hypothesis, $K_{P_{i_0}}(G)$ forces a $P_{i_0}$-coloring error of $c'$ in the generic component. But a $P_{i_0}$-coloring error of $c'$ is necessarily a $(P_1 \land P_2)$-coloring error of $c$. Hence, taking $A' = A \cap K_{P_i}(G)$, we have that $A'$ forces a $(P_1 \land P_2)$-coloring error of $c$ in the generic component.
\end{proof}

\section{Combinatorial dichotomies} 
This section will involve much more detailed constructions, so we will preemptively introduce some more notation to ease the description. We will almost exclusively be concerned with tuples of vertices from the same component of $G$. Hence, we define 
    \[V^n(G) = \{(x_1, \ldots, x_n) \in V(G)^n \mid \forall i, j \le n [x_i \sim_G x_j]\}.\]
If $G$ is $\Delta^1_1$ then so is $V^n(G)$. Also, if $a \in V^n(G)$ and $b \in V^m(G)$ then the statement $a \sim_G b$ should be naturally understood to mean that each coordinate of $a$ is in the same component as each coordinate of $b$.

\par
We will frequently want to quantify over points $y$ in the same $G$ component of a given point $x$. In light of the effective Lusin-Novikov uniformization of $\sim_G$, these quantifiers can essentially be treated as countable quantifiers, insofar as they do not increase the lightface projective complexity of a formula. To ease the process of these calculations, we will use the following notation for such quantifiers. If $x \in V^n(G)$, then the quantifier $\exists^{\sim_G x} y \in V^m(G) \cdots $ is shorthand for $\exists y \in V^m(G) ~ [y \sim_G x \land \cdots]$ (and similar for $\forall$). As mentioned, this is also equivalent to the expression $\exists k_1, \ldots, k_m \in \omega [y = (f_{k_1}(\pi_1(x)), \ldots, f_{k_m}(\pi_1(x))) \land \cdots]$, and so these quantifiers can be treated as countable.

\par
When reasoning with end selection, orientation along a component of $G$ will be very relevant. It will make things much clearer to refer to elements of $V^2(G) \setminus(=_{V(G)})$ as \term{steps}, and think about them as being a directed jump from one point in $G$ to another in the same component. Reflecting this, when a pair $a = (x, y) \in V^2(G) \setminus (=_{V(G)})$ should be thought of as a step, we will use the following alternate notation for the projection maps: we let $t(a) = x$ and $h(a) = y$, and we refer to $t(a)$ and $h(a)$ as the \term{tail} and \term{head} of $a$ respectively. Furthermore, we will let $\len(a)$ denote $d_G(x, y)$, being referred to as the \term{length} of $a$. To reflect that we require the length of a step to be positive, we use $V^2_+(G) = V^2(G) \setminus (=_{V(G)})$ to refer to the set of steps in $G$.

\par
When two steps $a$ and $b$ are in the same component, they can either point in the same direction or they can point in opposite directions. We'll use the notations $a \together b$ and $a \against b$ to denote these two situations. In the case that $a$ and $b$ point in opposite directions, there is further the case that $a$ and $b$ point towards each other, i.e. when $t(a), h(a), h(b), t(b)$ appear in that order along the component of $G$ they are all in. In this case, we will use the notation $a \rightarrow\leftarrow b$.

\par
Given an orientation for a component $C$ given by a step $a$, there is a unique bijection $F_a$ we can put on $C$ that generates $G \res C$ and such that $h(a) = F^{\len(a)}(t(a))$. It is easy to check that $F_a$ is uniformly $\Delta^1_1$ in the parameter $a$.

\begin{defn}
    For any $n \ge 1$, and 2-regular acyclic graphs $G, H$, a function $f : V(G) \to V(H)$ is called an \term{$n$-homomorphism} if $x \sim_G y$ implies $f(x) \sim_H f(y)$, and $n \ndiv d_G(x, y)$ implies $n \ndiv d_H(x, y)$.
\end{defn}

\begin{lemma}
    Suppose $G, H$ are 2-regular acyclic graphs, and $f: G \to H$ is a Borel $n$-homomorphism. Then if $H$ has a Borel solution to $\Vtx{n}$, then $G$ does as well.
\end{lemma}

\begin{proof}
    Suppose $H$ has a Borel solution to $\Vtx{n}$. By Lemma \ref{vtx equivalences}, there is a Borel, maximal, $n$-periodic set $A \subseteq V(H)$. Consider the equivalence relation $\sim_n$ on $V(H)$ defined by $x \sim_n y \Leftrightarrow d_H(x, y) < \infty \land n \div d_H(x, y)$. Each connected component of $H$ is then composed of $n$ distinct $\sim_n$ classes. Moreover, if $C$ is a connected component of $H$, then $A \cap C$ is exactly one $\sim_n$ equivalence class. 

    \par
    We claim $f^{-1}[A]$ is a Borel, maximal, $n$-periodic subset of $G$. If not, then there is a point $x \in V(G) \setminus f^{-1}[A]$ such that $d_G(x, y) \equiv n$ for all $y \sim_G x$ with $f(y) \in A$. Consider a path $P$ of length $n-1$ containing $x$. Then $d_G(x, y) < n$ for all $y \in P$, so $P$ is disjoint from $f^{-1}[A]$. Pairwise, any two vertices in $P$ must be sent to the same component $C$ of $H$, and have distance not a multiple of $n$. It follows that the function sending a vertex in $P$ to its $\sim_n$ class is an injection. As there are $n$ vertices in $P$, and $C$ has $n$ many $\sim_n$ classes, this function must be a surjection. Hence, there must be some vertex in $P$ that is sent to $A \cap C$, and so $f^{-1}[A]$ meets $P$. Thus, we have reached a contradiction.
\end{proof}

\subsection{Construction schemes}
Recall that a simplicial complex $\mathcal{C}$ is a collection of nonempty sets that is closed under taking nonempty subsets. Elements of $\mathcal{C}$ are called simplices, or simplex in the singular, and elements of $\bigcup \mathcal{C}$ are called the vertices of $\mathcal{C}$. If $I$ is any set, we let $\Delta(I)$ be the simplicial complex of all nonempty subsets of $I$.

\begin{defn}
    Fix a Polish space $X$, and a simplicial complex $\mathcal{C}$. A \term{construction scheme layer} (on $\mathcal{C}$) is an object with the data of a nonempty set $S(C) \subseteq X^C$ for each simplex $C \in \mathcal{C}$, subject to the condition that if $C, D \in \mathcal{C}$ with $C \subseteq D$, then $\pi_{C \subseteq D}[S(D)] = S(C)$, where $\pi_{C\subseteq D}$ is projection $X^D \to X^C$.
\end{defn}
\par

    \begin{itemize}
        \item If $S$ and $T$ are two construction scheme layers on the same simplicial complex, then we say $T$ is a \term{refinement} of $S$ if for all $C \in \mathcal{C}$ we have  $T(C) \subseteq S(C)$.
        \item If $S$ and $T$ are construction scheme layers on $\mathcal{C}$ and $\mathcal{D}$ respectively, we say $S$ is an \term{extension} of $T$ if $\mathcal{D} \subseteq \mathcal{C}$ and $S(D) = T(D)$ for all $D \in \mathcal{D}$.
        \item If $S$ is a construction scheme layer on $\mathcal{C}$ and $\mathcal{D} \subseteq \mathcal{C}$ then we can define the \term{restriction of $S$ to $\mathcal{D}$} as the construction scheme layer defined by
            \[(S \res \mathcal{D})(D) = S(D).\]
        \item If $f : I \to J$ is injective, $\mathcal{C}$ is a simplicial complex on $J$ and $S$ is a construction scheme layer on $\mathcal{C}$, then define the \term{pullback} of $S$ along $f$ to be the construction scheme $f^*S$ on $f^*\mathcal{C}  = \{f^{-1}[C] \mid C \in \mathcal{C}\}$ defined by
            \[f^*S(f^{-1}[C]) = \{x \circ f \mid x \in S(C)\}.\]
        Note that the precomposition by $f$ is intended as a change of coordinates from $X^C$ to $X^{f^{-1}[C]}$.
        \item If $f : I \to J$ is injective, $\mathcal{C}$ is a simplicial complex on $I$ and $S$ is a construction scheme layer on $\mathcal{C}$, then define the \term{pushforward} of $S$ along $f$ to be the construction scheme $f_*S$ on $f_*\mathcal{C}  = \{f[C] \mid C \in \mathcal{C}\}$ defined by
            \[f_*S(f[C]) = \{x \circ f^{-1} \mid x \in S(C)\}.\]
        Alternatively, a pushforward is just a pullback along $f^{-1} : \ran(f) \to I$

    \end{itemize}

\begin{ex} \label{construction example}
  We will recall a proof sketch of the $\mathbb{G}_0$ dichotomy, but using the language of construction scheme layers. Recall that, given a sequence $(s_n)_{n \in \omega}$ of strings that is dense in $2^{<\omega}$ and such that $\len(s_n) = n$, we define a graph $\mathbb{G}_{(s_n)}$ as a direct limit of finite trees $G_n$ whose vertex sets are $2^n$. We construct these trees recursively, starting with $G_0$ being a single point, and $G_{n+1}$ being two copies of $G_n$ along with an edge between ${s_n}^\frown0$ and ${s_n}^\frown1$. Then $(x, y) \in \mathbb{G}_{(s_n)}$ if and only if there is an $n$ such that $(x \res n, y \res n) \in G_n$. While the graph $\mathbb{G}_{(s_n)}$ depends on the sequence $(s_n)_{n \in \omega}$, its properties do not, and so we will just declare $\mathbb{G}_0 = \mathbb{G}_{(s_n)}$ for some choice of sequence.

  \par
  Now, suppose we have a $\Sigma^1_1$ graph $G$ on a space $X$. We may define the property of subsets of $X$ by
  \begin{align*}
    \Phi[X] &\Leftrightarrow X \text{ is an independent subset of $G$}\\
    &\Leftrightarrow \forall x, y \in X ~ [(x, y) \notin G].
  \end{align*}
  The latter definition makes it clear that $\Phi$ is $\Pi^1_1$ on $\Sigma^1_1$. Hence, we may define the kernel
    \[K = X \setminus \bigcup \{A \in \Delta^1_1(X)\mid \Phi[A]\}.\]
  If $K$ is empty, then $X$ is covered by $\Delta^1_1$, $G$-independent sets. By $\Delta^1_1$ selection, we may define a countable $\Delta^1_1$ coloring of $X$.

  \par
  Now, the interesting case is when $K$ is nonempty, and this is where construction scheme layers show up. By $\Pi^1_1$ reflection, any nonempty $\Sigma^1_1$ subset of $K$ must not be $G$-independent. In other words, for any nonempty $\Sigma^1_1$ subset $A \subseteq K$, we must have $A^2 \cap G \neq \emptyset$. We will use this to build a series of construction scheme layers that will define a continuous homomorphism $f : \mathbb{G}_0$. Specifically, for each $m$, let $I_m = V(G_m)$. Take $X = V(G)$. We build a construction scheme layer $S_m$ on the simplicial complex $\mathcal{C}_m$ consisting of all singletons and all sets of adjacent vertices (a.k.a. edges). For each vertex $t \in G_m$, we think of $S_m(\{t\})$ as an approximation of $f[N_t]$. For any edge $(s, t) \in G_m$, we think of $S_m(\{s, t\})$ as an approximation of the set of edges in $G$ that an edge $(x, y)$ in $(N_s \times N_t) \cap \mathbb{G}_0$ might get sent to. As such, we require that $S_m(\{s, t\}) \subseteq G$, identifying $X^{\{s, t\}}$ with $X^2$.
    
  \par
  Additionally, we want these construction scheme layers to cohere. For each $m$ there are two inclusions $h_0, h_1$ of $G_m$ into $G_{m+1}$. For each $i = 0, 1$, we require that the pullback $h_i^*S_{m+1}$ is a refinement of $S_m$. Viewed another way, we may identify $G_m$ with either of its images in $G_{m+1}$. In which case, $S_{m+1}$ restricted to either of these images should be a refinement of $S_m$. Now, if we set things up correctly, we may define a continuous function $f: 2^\omega \to X$ by taking $f(x)$ to be the unique element of the intersection 
    \[\bigcap_{n \in \omega} S_n(\{x \res n\}).\]
  Note that this intersection does not \textit{literally} make sense, as each $S_{n}(\{x \res n\})$ is a subset of $X^{\{x \res n\}}$. However, we may identify these all together as just $X$. 

  \par
  Moreover, we may do the same thing for edges in $\mathbb{G}_0$. Each $(x, y) \in \mathbb{G}_0$ shows up as an edge $(x \res n, y \res n) \in G_n$ for cofinitely many $n \in \omega$. If we can guarantee that $\bigcap_{n >> 0} S_n(\{x \res n, y \res n\})$ is a singleton, it must be equal to $\{(f(x), f(y))\}$. Hence, $(f(x), f(y)) \in G$. The final ingredient in the picture, then, is ensuring that these intersections are singletons. For this, we employ a fixed player 2 winning strategy of the Choquet game for analytic sets.
\end{ex}

\begin{defn}
  Let $S$ be a construction scheme layer on a simplicial complex $\mathcal{C}$ with vertex set $I$. A \term{realization} of $S$ is an element $\overline{x} \in X^I$ such that $\pi_C(\overline{x}) \in S(C)$ for all $C \in \mathcal{C}$. We say $S$ is \term{realizable} if it has a realization.
\end{defn}

In a sense, the entire point of a construction scheme layer is that each set $S(C)$ enforces some restriction on the set of realizations. Of course, the maximal amount of control can be imposed by $S(I)$ if $I \in \mathcal{C}$. In this case, $S(I)$ \textit{is} the set of realizations, and the entire construction scheme layer can be defined in terms of $S(I)$ since $S(C) = \pi_{C \subseteq I}[S(I)]$ for all $C \in \mathcal{C}$. In the case that $I \in \mathcal{C}$, we say that $S$ is \term{complete}. The following definition and proposition describe how complete construction scheme layers interact with realizations.

\begin{defn}
  A construction scheme layer $S$ is \term{virtually complete} if $S$ can be extended to a complete construction scheme layer. We call such an extension a \term{completion} of $S$.
\end{defn}

Let us inspect the implications of being virtually complete. Suppose $S'$ is a completion of $S$. As mentioned before, $S'$ is entirely determined by $A = S'(I)$. Now, as $S'$ extends $S$, we have $S(C) = \pi_{C \subseteq I}[A]$ for every $C \in \mathcal{C}$. It follows that every element of $A$ must be a realization of $S$. But perhaps more importantly, for any $C \in \mathcal{C}$ and $\overline{x} \in S(C)$, there is some realization $\overline{y}$ such that $\pi_{C\subseteq I}(\overline{y}) = \overline{x}$. Hence, saying that a construction scheme layer is virtually complete essentially means that there are realizations that extend any given approximation in any $S(C)$. 

\par
One way to summarize this is that $S$ is virtually complete if its set of realizations determines a completion of $S$. Or, in symbols, if for all $C \in \mathcal{C}$,
  \[S(C) = \pi_{C \subseteq I}\left[\bigcap_{D \in \mathcal{C}} \pi_{D \subseteq I}^{-1}[S(D)]\right].\]
In general, not every construction scheme layer is virtually complete. However, we can still say something weaker

\begin{prop}
  If $S$ is realizable, then there exists a virtually complete refinement of $S$.
\end{prop}
\begin{proof}
  In fact, this virtually complete refinement will be determined by $S$'s  set of realizations. Define
    \[S'(C) = \pi_{C \subseteq I}\left[\bigcap_{D \in \mathcal{C}} \pi_{D \subseteq I}^{-1}[S(D)]\right].\]
  Then $S'$ is virtually complete and refines $S$. 
\end{proof}


  

The following lemmas are the basic tools needed for manipulating construction schemes

\begin{lemma} \label{gluing}
    (Gluing Lemma) Suppose $S$ and $T$ are construction scheme layers on simplicial complexes $\mathcal{C}$ and $\mathcal{D}$ respectively. If $S \res [\mathcal{C} \cap \mathcal{D}] = T \res [\mathcal{C} \cap \mathcal{D}]$, then there is a construction scheme layer $U$ on $\mathcal{C} \cup \mathcal{D}$ extending both $S$ and $T$.
\end{lemma}
\begin{proof}
    Simply define $U(C) = S(C)$ for $C \in \mathcal{C}$ and $U(D) = T(D)$ for $D \in \mathcal{D}$. This will be well-defined because of the hypothesis that $S \res [\mathcal{C} \cap \mathcal{D}] = T \res [\mathcal{C} \cap \mathcal{D}]$, and it will be a construction scheme layer because both $S$ and $T$ are.
\end{proof}

We observe that this gluing construction works on a collection $\{S_i\}$ as long as the condition of the lemma holds pairwise between $S_i, S_j$.

\begin{defn}
    Suppose $\mathcal{C}$ is a simplicial complex. Let $\mathcal{M} \subseteq \mathcal{C}$ be the maximal simplices in $\mathcal{C}$ with respect to inclusion. An \term{update order} is a tree $U$ on $\mathcal{M}$ such that for any path $P$ in $U$ between $M_1, M_2$, and any other vertex $N$ in $P$, we have $M_1 \cap M_2 \subseteq N$. A simplicial complex is called \term{updatable} if there exists an update order for it.
\end{defn}

\begin{lemma}
    If $\mathcal{C}$ is updatable, then every construction scheme layer on $\mathcal{C}$ is virtually complete.
\end{lemma}

\begin{proof}
    We prove this by induction on the size of the set $\mathcal{M}$ of maximal simplices of $\mathcal{C}$. Let $I$ be the vertices of $\mathcal{C}$. Firstly, if $|\mathcal{M}| = 1$ then $I$ must be the unique maximal simplex. Hence, any construction scheme layer on $\mathcal{C}$ is already a completion of itself.

    \par
    Next suppose $|\mathcal{M}| = 2$. Let $\mathcal{M} = \{M_1, M_2\}$. Define
        \[A = \pi_{M_1 \subseteq I}^{-1}[S(M_1)] \cap \pi_{M_2 \subseteq I}^{-1}[S(M_2)].\]
    We claim $A$ determines a completion of $S$. That is, $\pi_{C \subseteq I}[A] = S(C)$ for all $C \in \mathcal{C}$. It suffices to check this $\pi_{M \subseteq I}[A] = S(M)$ for $M \in \mathcal{M}$; any other $C \in \mathcal{C}$ is contained in some maximal $M$, in which case
        \[\pi_{C \subseteq I}[A] = \pi_{C \subseteq M}[\pi_{M \subseteq I}[A]] = \pi_{C \subseteq M}[S(M)] = S(C).\]
    The definition of $A$ is symmetrical with respect to $M_1$ and $M_2$, so we will just show that $\pi_{M_1 \subseteq I}[A] = S(M_1)$. The inclusion $\pi_{M_1 \subseteq I}[A] \subseteq S(M_1)$ is clear. For the reverse inclusion, suppose $b_1 \in S(M_1)$. We need to find an $a \in A$ so that $\pi_{M_1 \subseteq I}(a) = b_1$. This amounts to finding a $b_2 \in S(M_2)$ so that $\pi_{M_1 \cap M_2 \subseteq M_1}(b_1) = \pi_{M_1 \cap M_2 \subseteq M_2}(b_2)$; then we can put $b_1$ and $b_2$ together to get $a$. This is easy though, since
        \[\pi_{M_1 \cap M_2 \subseteq M_1}(b_1) \in \pi_{M_1 \cap M_2 \subseteq M_1}[S(M_1)] = S(M_1 \cap M_2) = \pi_{M_1 \cap M_2 \subseteq M_2}(M_2).\]
    \par

    Now suppose $|\mathcal{M}| > 2$. Let $U$ be an update order on $\mathcal{C}$. Take $M$ to be a leaf of $U$, and let $N$ be its unique neighbor. Let $\mathcal{C}'$ be the simplicial complex whose maximal simplices are $\mathcal{M} \setminus \{M\}$, and let $I' = \bigcup \mathcal{M}'$. Notice now that for any $M' \in \mathcal{M} \setminus \{M\}$, we have
        \[M \cap M' \subseteq N,\]
    since $U$ is an update order and every path to $M$ must go through $N$. Hence, we have
        \[I' \cap M = N \cap M\]
    It follows that
        \[\Delta(I') \cap \Delta(M) = \Delta(N \cap M) \tag{$*$}.\]
    
    \par
    By induction, $S \res \mathcal{C}'$ is virtually complete. Let $T$ be a completion of $S \res \mathcal{C}'$. Because of $(*)$ and the fact that $T(N \cap M) = S(N \cap M)$, we may glue $T$ and $S \res \Delta(M)$ to a construction scheme layer $S'$ on $\Delta(I') \cup \Delta(M)$. Observe now that $\Delta(I') \cup \Delta(M)$ contains two maximal simplices. Moreover, $S'$ extends $S$, so a completion of $S'$ would be a completion of $S$. Hence, we have reduced this to the case $|\mathcal{M}| = 2$.
\end{proof}

\noindent\textit{Remark:} The proof of this lemma suggests how an update order could be constructed in general. If $M, N$ are maximal simplices so that $M' \cap M \subseteq N$ for all $M' \neq M$, then $M$ should be a leaf of the update order connected to $N$. Then we can remove the leaves and recursively apply this process to the remainder. If this process stops before we've exhausted the maximal simplices of $\mathcal{C}$, then $\mathcal{C}$ is not updatable.

\begin{lemma} \label{update}
    (Update Lemma) If $S$ is a virtually complete construction scheme layer on a simplicial complex $\mathcal{C}$, and we have a set $A \subseteq S(C_0)$ for some simplex $C_0 \in \mathcal{C}$, then there exists a refinement $T$ of $S$ such that $T(C_0) = A$. Moreover, if $S$ and $A$ are both $\Sigma^1_1$, then $T$ can be chosen to be $\Sigma^1_1$. 
\end{lemma}

\begin{proof}
    Let $I$ be the vertices of $\mathcal{C}$. As $S$ is virtually complete, let $S'$ be a completion of $S$. Define
        \[B = S'(I) \cap \pi_{C_0 \subseteq I}^{-1}[A]\]
    Since $\pi_{C_0 \subseteq I}[S'(I)] = S(C_0) \supseteq A$, we have that $B$ is nonempty. Then we may define $T$ on $\mathcal{C}$ by
        \[T(C) = \pi_{C \subseteq I}[B].\]
    In other words, if $T'$ is the construction scheme layer on $\Delta(I)$ determined by $T'(I) = B$, then $T = T' \res \mathcal{C}$. We verify that
        \[T(C_0) = \pi_{C_0 \subseteq I}[S'(I) \cap \pi_{C_0 \subseteq I}^{-1}[A]] = A.\]

    Finally, if $S$ is $\Sigma^1_1$, then we can choose $S'$ to be the completion determined by
        \[S'(I) = \{a \in X^I \mid \forall C \in \mathcal{C} ~ \pi_{C \subseteq I}(a) \in S(C)\}.\]
    In this case, $S'(I)$ is $\Sigma^1_1$. If $A$ is also $\Sigma^1_1$, then $B$ will be too, and hence $T$ will be $\Sigma^1_1$.
\end{proof}

\newcommand{\biinf}{\mathop{\text{Biinf}}}

\subsection{Dichotomy for $\Vtx{p}$}

We build two graphs via a direct limit construction. We first show the construction of both graphs, and then simultaneously prove the basic properties about them that we will use. Both these graphs assume that $p$ is an odd prime.

\par
\noindent \textbf{Definition of $\gnoend$}. Firstly, we define $\gnoend$, which will be a graph on $2^\omega$. For $n \in \omega$, we'll use $2^n$ to denote the set of binary strings of length $n$. If $\sigma \in 2^{\le \omega}$ then we can define $\iota_n^\sigma$ to be the map $2^n \to 2^{n + |\sigma|}$ sending $t$ to $t^\frown \sigma$. Note that if $\sigma \in 2^{<\omega}$ and $\tau \in 2^{\le \omega}$ then $\iota_n^{\sigma^\frown \tau} = \iota_{n + |\sigma|}^\tau \circ \iota_n^\sigma$. As is typical, we fix a sequence $(s_n)_{n \in \omega}$ that is dense in $2^{<\omega}$ such that $|s_n| = n$. While the resulting graph we construct will depend on this sequence, its resulting properties will not. 

\par
Now, we recursively define a graph $\gnoend_n$ on $2^n$ for each $n \in \omega$. As we go, we will ensure that each $\gnoend_n$ is a path graph, and that for each $n \in \omega$ and $b \in\{0, 1\}$ each image $\iota_n^b[2^n]$ contains exactly one of the two leaves of $\gnoend_{n+1}$. As such, for $n > 0$ we will let $\ell_n^b$ denote the leaf of $\gnoend_n$ in $\text{ran}(\iota_{n-1}^b)$. That is, $\ell_n^b$ is the leaf of $\gnoend_n$ ending with $b$.

\par
First, let $\gnoend_0$ be the unique path graphs on $2^0$ and $2^1$ respectively. Next, suppose $\gnoend_n$ is defined for some $n$. We claim there is a leaf $\ell$ of $\gnoend_n$ such that $d_{\gnoend_n}(s_n, \ell) \not\equiv (p - 1)/2 \pmod{p}$. Otherwise, the distance between the two leaves of $\gnoend_n$ would be $\equiv -1 \pmod{p}$. But that would mean the number of vertices in $\gnoend$ is a multiple of $p$. This is impossible as $|V(\gnoend_n)|$ is a power of 2. Fix one such leaf $\ell$ so that $d_{\gnoend_n}(s_n, \ell) \not\equiv 1 \pmod{p}$. Define $\gnoend_{n+1}$ to be the minimal graph such that each $\iota_n^b$ is a graph embedding for $b \in \{0, 1\}$, and so that ${\ell}^\frown 0$ and ${\ell}^\frown 1$ are adjacent. Finally, we define $\gnoend$ to be the minimal graph on $2^\omega$ making each $\iota_n^\sigma$ a graph embedding, for $n \in \omega$ and $\sigma \in 2^\omega$.

\par \medskip
\noindent \textbf{Definition of $\gend$.} The second graph $\gend$ has a similar construction to $\gnoend$, except we need to add additional vertices in each stage $\gends_n$. We fix labels for these ahead of time. Let $P_0$ be a path of length $\tfrac{p-1}2$. For each $n > 0$, let $P_n$ be a path such that $\len(P_n) \equiv 3(-1)^n\cdot\tfrac{p-1}2 - 2 \pmod{p}$. Let $u_n$ and $v_n$ pick out the two leaves of $P_n$. As it will be convenient to treat all the vertices of our graphs $\gends_n$ as strings, we will consider the vertices of each $P_n$ as just formal symbols, and write expressions such as $v^\frown \sigma$, for some $\sigma \in 2^{\le\omega}$ and $v \in P_n$. (Alternatively, we could assign each vertex $v \in P_n$ a natural number $\ge 2$, and consider strings in $\omega^{\le\omega}$).

\par
For $n < \omega$, define
    \[X_n  = \bigcup_{m \le n} \{v^\frown \sigma \mid v \in V(P_n), \sigma \in 2^{n-m}\},\]
and let
    \[X_\omega = \bigcup_{m \in \omega} \{v^\frown \sigma \mid v \in V(P_n), \sigma \in 2^\omega\}.\]
Similar to before, we can still define maps $\tilde{\iota}_n^\sigma : X_n \to X_{n + |\sigma|}$ for $\sigma \in 2^{\le \omega}$ by $t \mapsto t^\frown \sigma$. Except now, $X_{n+1}$ is no longer the union of the ranges $\text{ran}(\tilde{\iota}_n^b)$, and instead we have
    \[X_{n+1} = \text{ran}(\tilde{\iota}_n^0) \cup \text{ran}(\tilde{\iota}_n^1) \cup V(P_{n+1})\]
This time, we will recursively define $\gends_n$ to be \textit{directed} paths on $X_n$. We let $\ell_n$ and $r_n$ denote the start and end respectively of $\gends_n$, as a directed path. In fact, we'll ensure in the construction that $\ell_n = {u_0}^\frown0^n$ and $r_n = {v_0}^\frown1^n$. 

\par
Firstly, $X_0$ consists of just the vertices from $P_0$, so let $\gends_0 = P_0$. Next, suppose $\gends_n$ is defined. Let $\gends_{n+1}$ be the minimal graph on $X_{n+1}$ making each map $\tilde{\iota}^b_n$ a graph homomorphism, and containing the additional edges: $({r_n}^\frown 0, u_n)$, $(v_n, {\ell_n}^\frown 1)$, and all edges in $P_n$. Finally, let $\gends$ be the minimal graph on $X_\omega$ making each $\tilde{\iota}_n^x$ a graph homomorphism, for $n \in \omega$ and $x \in 2^\omega$. Now, we let $\gend$ be the symmetrization of $\gends$.

\begin{lemma} \label{gends len}
    Treating each $\gends_n$ as a path, we have
        \[\len(\gends_n) \equiv \tfrac{p-1}2 \cdot (-1)^n \pmod{p}\]
\end{lemma}
\begin{proof}
    We prove this by induction on $n$. At $n = 0$, we have $\len(\gends_0) = \len(P_0) = \tfrac{p-1}2$. Also, for any $n$ the following recurrence is satisfied:
        \[\len(\gends_{n+1}) = 2\len(\gends_{n}) + 2 + \len(P_{n+1}).\]
    Applying induction, we get
    \begin{align*}
        2\len(\gends_n) + 2 + \len(P_n) &\equiv 2 \cdot \tfrac{p-1}2 \cdot (-1)^n + 2 + \len(P_{n+1})
    \end{align*}
    From our stipulations on $\len(P_n)$, we have $\len(P_n) + 2 \equiv 3\cdot \tfrac{p-1}2 \cdot (-1)^n \pmod{p}$. Then
    \begin{align*}
        2 \cdot \tfrac{p-1}2 \cdot (-1)^n + 2 + \len(P_{n+1})
        &\equiv 2\cdot \tfrac{p-1}2 \cdot (-1)^n - 3\cdot \tfrac{p-1}2 \cdot (-1)^n\\
        &\equiv -\tfrac{p-1}2 \cdot (-1)^n \\
        &\equiv \tfrac{p-1}2 \cdot (-1)^{n+1} \pmod{p}.
    \end{align*}
    This completes the induction.
\end{proof}

\par
There is a lot in common between $\gnoend$ and $\gend$. To abstract some of the properties of both constructions, we verify the following proposition:

\begin{prop} \label{abstract obstructions}
    \par
    For $H = \gnoend$ or $\gend$, there is a sequence $H_n$ of finite paths as well as a directed system of embeddings $i_n^\sigma: H_n \to H_{n + |\sigma|}$ for $\sigma \in 2^{\le \omega}$ (where $H_\omega = H$) such that
    \begin{enumerate}
        \item $x \mathrel{H} y \Leftrightarrow \exists n \in \omega ~ \exists t, t' \in H_n ~ \exists \sigma \in 2^\omega ~[t \mathrel{H_n} t' \land (x, y) = (i_n^\sigma(t), i_n^\sigma(t'))].$
        \item If $t \in H_n$ is a leaf, then there is some $\sigma \in 2^n$ and leaf $\ell \in H_0$ with $t = i_0^\sigma(\ell)$. 
        \item $V(H)$ has a Polish topology induced by the basic clopen sets:
            \[N_t = \{i_n^\sigma(t) \mid \sigma \in 2^\omega\},\]
    indexed by $t \in H_n$ for all $n \in \omega$. Moreover, this topology has a compatible, complete metric such that for $t \in H_n$,
        \[\text{diam}(N_t) \le 2^{-n},\]
    and for any fixed $t$, the map $\sigma \mapsto i_n^\sigma(t)$ is a homeomorphism with $2^\omega$. 
        \item Finally, there is a collection of vertices $S \subseteq \bigcup_{n \in \omega} H_n$ so that
    
        \begin{itemize}
            \item for any $m \in \omega$ and $t \in H_m$, there exists some $\sigma \in 2^{<\omega}$ so that $i_m^\sigma(t) \in S$.
            \item For any $s \in S$,
                \[d_{H_{n+1}}(i_n^0(s), i_n^1(s)) \not \equiv 0 \pmod{p}\]
            where $s \in H_n$.
        \end{itemize}
    \end{enumerate}

\end{prop}
\begin{proof}
    Since $H$ represents either one of these graphs, we will now only use Greek letters $\sigma$, $\tau$, etc. to refer to elements of $2^{\omega}$, and reserve $x, y, z$ for elements of $V(H)$. Points (i)-(iii) are clear for both. Towards (iv), we consider $H = \gnoend$ first. Let $S = \{s_n \mid n \in \omega\}$. Since the sequence is dense in $2^{<\omega}$, it satisfies the first condition. As for the second condition, we need to show $d_{H_{n+1}}({s_n}^\frown 0, {s_n}^\frown 1) \not\equiv 0 \pmod{p}$. In constructing $H_{n+1}$, we chose a leaf $\ell$ of $H_n$ so that $d_{H_n}(s_n, \ell) \not\equiv (p - 1)/2 \pmod{p}$. Then in $H_{n+1}$ we connected $\ell^\frown 0$ and $\ell^\frown 1$. Hence, the path from ${s_n}^\frown 0$ to ${s_n}^\frown 1$ goes through $\ell^\frown 0$ and $\ell^\frown 1$. Then we can calculate that
        \[d_{H_{n+1}}({s_n}^\frown 0, {s_n}^\frown 1) = 2 d_{H_n}(s_n, \ell) + 1 \not\equiv 0 \pmod{p}.\]
    
    \par
    Now considering $H = \gend$, we can take $S$ to be everything. For any $s \in H_n$, the path between $s^\frown 0$ and $s^\frown 1$ is mediated by the subpath ${r_n}^\frown 0 - P_{n + 1} - {\ell_n}^\frown 1$. Hence,
        \[d_{H_{n+1}}(s^\frown 0, s^\frown 1) = d_{H_{n+1}}(s, r_n) + \len(P_{n+1}) + 2 + d_{H_{n+1}}(s, \ell_n).\]
    Notice now that $d_{H_{n+1}}(s, r_n) + d_{H_{n}}(\ell_n, s) = d_{H_{n}}(\ell_n, r_n) = \len(\gends_n)$. Hence, we have
        \[d_{H_{n+1}}(s^\frown 0, s^\frown 1) = \len(\gends_n) + \len(P_{n+1}) + 2.\]
    Then according to Lemma \ref{gends len},
    \begin{align*}
        \len(\gends_n) + \len(P_{n+1}) + 2 &\equiv \tfrac{p-1}2 \cdot (-1)^n -3 \cdot \tfrac{p-1}2 \cdot (-1)^n\\
        &\equiv -2 \cdot\tfrac{p-1}2 \cdot(-1)^n\\
        &\not\equiv 0 \pmod{p}
    \end{align*}
\end{proof}

\begin{prop} \hspace{2cm} \label{obstruction properties}
    \par 
    \begin{enumerate}
        \item Both $\gnoend$ and $\gend$ are Borel, acyclic graphs with maximum degree 2.
        \item Both $\gnoend$ and $\gend$ contain a dense, $G_\delta$, invariant subset on which they are 2-regular
        \item Neither $\gnoend$ nor $\gend$ have a Baire measurable solution to \Vtx{3}
    \end{enumerate}
\end{prop}
\begin{proof}
Using Proposition \ref{abstract obstructions}, we may work in the abstract using the notation of the proposition. However, we'll add one more piece of notation. For both graphs there is a sense in which it makes sense to talk about $x \res n$ for some $x \in V(H)$ and $n \in \omega$. For $\gnoend$ it is clear, since $V(\gnoend) = 2^\omega$. Observe that in this case $x \res n$ is the unique element of $H_n = \gnoend_n$ such that there is a $\sigma \in 2^\omega$ with $x = i_n^\sigma(x \res n)$. However, if we try to extend this definition to the case $H = \gend$, we see that this might not always exist if $n$ is too small for a given $x \in V(H)$. It is still the case that this element is unique if it exists, and for a given $x$, this element will exist for sufficiently large $n$. So, we will use $x \res n$, but only after ensuring $n$ is large enough so that it is defined.

\par 
For (i), it is clear that $H$ is Borel. Applying Proposition \ref{abstract obstructions} (i) multiple times, we get that for any finite subset of vertices $T \subseteq V(H)$, there is an $n \in \omega$ so that $x \res n$ exists for all $n$, and for all $x, x' \in T$:
    \[(x, x') \in H \Leftrightarrow (x \res n, x' \res n) \in H_n.\]
Now, each $H_n$ is a path, so it follows from the previous observation that $H$ is acyclic and has maximum degree 2. Otherwise, a witness against one of these, i.e. a vertex of degree greater than 2 or a cycle, would be witnessed in some finite $H_n$.

\par
Next we show (ii). For each $n$, let $L_n$ be the set of leaves in $H_n$. For each $\ell \in L_{n+1}$, there must be some $\ell' \in L_n$ and some $b$ so that $\ell = i_n^b(\ell')$. Then we have
    \[\bigcup_{\ell \in L_{n+1}} N_{\ell} \subseteq \bigcup_{\ell' \in L_{n}} N_{\ell'}.\]
Consider the intersection 
    \[I = \bigcap_{n \in \omega} \bigcup_{\ell \in L_{n}} N_{\ell}.\]
We claim $|I| \le 2$. Suppose not. Then there are three distinct points $x_0, x_1, x_2 \in I$. There must be some $n$ large enough so that $x_j \res n$ is defined for each $j = 0,1,2$ and $x_j \res n \neq x_{j'} \res n$ for $j \neq j'$. But in this case, the $x_j \res n$'s can't all be leaves in $H_n$. Hence, this is a contradiction.

\par
Now, define the equivalence relation $E$ on $V(H)$ by
    \[x\mathrel{E} x' \Leftrightarrow \exists n \in \omega ~\exists \sigma \in 2^\omega ~ [x, x' \in \ran(i_n^\sigma)].\]
In fact, $E$ is the connectedness relation for $H$. Let $Z = [I]_E$. We claim that all $x \in 2^\omega \setminus Z$ have degree 2. Then since $Z$ is $H$-invariant, $H \res (V(H) \setminus Z)$ is 2-regular. Moreover, $V(H)$ is a perfect polish space since each basic open set is homeomorphic to $2^\omega$, and $Z$ is countable, so $V(H) \setminus Z$ is dense and $G_\delta$. Let $x \in V(H) \setminus Z$. To show that $\deg_H(x)$ is at least 2, it suffices to show that for some $n$ large enough, $\deg_{H_n}(x \res n) \ge 2$. But if this is false, this would mean exactly that $x \in I$. Thus, the claim is shown.

\par
For (iii), suppose to the contrary that there were a Baire measurable solution to \Vtx{$p$} on $H$. That is, there is some Baire measurable, $p$-periodic set $A$ that meets every $\gnoend$ component. Then either $A$ is meager, or there is some basic open set $N_t$ on which $A$ is comeager. First suppose $A$ is comeager on some $N_t$. Find some $\sigma \in 2^{<\omega}$ with $i_n^\sigma(t) \in S$. Let $s = i_n^\sigma(t)$, let $m = n + |\sigma|$, and let $s' = i_m^0(s)$ and $s'' = i_m^1(s)$. Then $A$ is still comeager in $N_{s'}$ and $N_{s''}$. However, $N_{s'}$ and $N_{s''}$ are homeomorphic via the map $f$ whose graph is $\{(i_m^{0^\frown \tau}(s), i_m^{1^\frown \tau}(s)) \mid \tau \in 2^\omega\}$. Hence, the preimage of $A \cap N_{s''}$ under this homeomorphism is comeager in $N_{s'}$ as well. In particular, there is some $x \in A \cap N_{s'} \cap f^{-1}[A \cap N_{s''}]$. Take $\tau \in 2^\omega$ so that $x = i_m^{0^\frown \tau}(s)$ and let $y = f(x) = i_m^{1^\frown \tau}(s)$. We know thus far that $x$ and $y$ are both in $A$. But this is a problem, because we can calculate
  \[d_H(x, y) = d_{H_{m+1}}(x \res m + 1, y \res m + 1) = d_{H_{m+1}}(s', s'').\]
Indeed, we chose $s \in S$, which means $d_{H_{m+1}}(s', s'') \not\equiv 0 \pmod{p}$. Hence, this contradicts $A$ being $p$-periodic.

\par
We complete the proof by showing $A$ cannot be meager. We will use the meagerness of $A$ to build a component of $G$ which $A$ does not meet. For each $n$, define
    \[B_n = \{\sigma \in 2^\omega \mid \forall t \in H_n ~ i_n^\sigma(t) \notin A\}.\]
For each $n$, we have that $B_n$ is comeager in $2^\omega$ since $\sigma \mapsto i_n^\sigma(t)$ is a homeomorphism for any fixed $t$. Then define
    \[C_n = \{\sigma \in 2^\omega \mid \sigma \setminus n \in B_n\}.\]
Again, each $C_n$ is comeager since $\sigma \mapsto t^\frown \sigma$ is a homeomorphism for each fixed $t \in 2^n$, and $2^\omega$ is covered by the images of these maps. Now, take any $\sigma_* \in \bigcap_n C_n$. Consider the component that $\sigma_*$ creates. That is,
    \[D = \bigcup_{n \in \omega} i_n^{\sigma_* \setminus n}[H_n].\]
By construction, $D \cap A$ is empty.
\end{proof}

Now we can prove the main theorem of the section, which we will re-state:
\begin{thmn}[\ref{dichotomy}]
    Let $p$ be an odd prime. If $G$ is a Borel graph then exactly one of the following holds:
    \begin{enumerate}
        \item $G$ has a Borel solution to $\Vtx{p}$
        \item There is a continuous $p$-homomorphism from one of $\gend$ and $\gnoend$ into $G$
    \end{enumerate} 
\end{thmn}
For the remainder of this section, we will fix one Borel graph $G$. By relativization, we may assume that $G$ is $\Delta^1_1$. The exclusivity of the two above cases follows easily from Proposition \ref{obstruction properties} (iii). Let $K_p$ and $K_\to$ be the kernels of $\Vtx{p}$ and $\End$ on $G$ respectively. While in the effectivization section, it was convenient for kernels to be subsets of $G$, for this section it will be more convenient for them to be subsets of $V(G)$. Since kernels are $G$-invariant, there is an obvious way to interchange these definitions.

\par
If $K_p$ is empty, then we know we are in case (i) by Proposition \ref{kernel empty}. Lemmas \ref{case end} and \ref{case no end} show that when $K_p \neq \emptyset$, we are in the case (ii). Hence, they are all that remains for the proof of Theorem \ref{dichotomy}.

\begin{lemma} \label{fix remainder}
  If $A \subseteq K_p$ is $\Sigma^1_1$ and nonempty, then there exists an $r \in \{1, 2, \ldots, p-1\}$ and a nonempty, $\Sigma^1_1$ subset $R \subseteq A$ so that for any other nonempty, $\Sigma^1_1$ subset $B \subseteq R$, we can find $b, b' \in B$ with $d(b, b') \equiv r \pmod{p}$
\end{lemma}
\begin{proof}
    Suppose this is false. That is, for any $r \in \{1, 2, \ldots, p-1\}$ and a nonempty, $\Sigma^1_1$ subset $A' \subseteq A$, there exists some nonempty, $\Sigma^1_1$ subset $B \subseteq A'$ so that $d(b, b') \not\equiv r \pmod{p}$ for all $b, b' \in B$. Then iteratively set $A_0 = A$, and for each $r \in \{1, 2, \ldots, p-1\}$ let $A_r \subseteq A_{r-1}$ be nonempty, $\Sigma^1_1$ such that $d(a, a') \not\equiv r \pmod{p}$ for all $a, a' \in A_r$. Now, $A_{p-1}$ is nonempty, $\Sigma^1_1$ and $d(a, a') \not\equiv r \pmod{p}$ for any $r \in \{1, 2, \ldots, p-1\}$ and $a, a' \in A_r$. Hence, $d(a, a') \equiv 0 \pmod{p}$ for all $a, a' \in A_r$. This contradicts $A_r \subseteq K_p$.
\end{proof}

\medskip
One tool we will use to `enrich' subsets of our kernels is to restrict to subsets where certain properties show up bi-infinitely in a set. Abstractly, suppose we have a component $C$, some base point $b \in C$, and some property $\varphi(x; b)$ of other points $x$ in $C$, perhaps with reference to the base point $b$. We can say that $\varphi$ occurs bi-infinitely in $C$ if in both directions away from $b$, there exist points $x \in C$ arbitrarily far away satisfying $\varphi(x; b)$. Notably, $\varphi$ occurring bi-infinitely is a property of $C$ independent of the choice of $b$. With that in mind, we may introduce a quantifier ``$\exists^\leftrightarrow x$'' which behaves as follows:
    \[\exists^\leftrightarrow x ~ \varphi(x; b) \Leftrightarrow \varphi(x; b) \text{ occurs bi-infinitely in } [b].\]
Saying $\varphi(x; b)$ occurs bi-infinitely in $[b]$ is equivalent to something along the lines of
    \[\forall n ~ \exists x_1, x_2 \sim b ~ [\text{$x_1$ and $x_2$ appear on either side of $b$} \land d_G(x_i) > n \land \varphi(x_i; b)].\]
All the quantifiers are countable, and the statement of $x_1$ and $y_1$ appearing on either side of $b$ with distance greater than $n$ is $\Delta^1_1$ since $G$ is. In particular, the complexity of $\exists^\leftrightarrow x ~ \varphi(x; b)$ correlates to that of $\varphi$ in that, if $\varphi$ is $\Delta^1_1$, $\Sigma^1_1$, or $\Pi^1_1$ then so is $\exists^\leftrightarrow x ~ \varphi(x; b)$.

\par
The significance of looking at where property $\varphi$ occurs bi-infinitely is that, if the property occurs somewhere on a component $C$, but not bi-infinitely, and $\varphi$ is nice enough, that gives us a way to select a point in that component: just look at the first point the property stops holding. Hence, we can often find a $\Delta^1_1$ transversal of $G$ on a set where $\varphi$ fails to occur bi-infinitely.

\begin{lemma} \label{case no end}
    If $K_p \cap K_\to \neq \emptyset$ then there is a continuous $p$-homomorphism $\gnoend \to G$.
\end{lemma}

\begin{proof}
  We may find an $r \in \{1, \ldots, p-1\}$, and a nonempty $\Sigma^1_1$ set $R \subseteq K_p \cap K_\to$ as in Proposition \ref{fix remainder}. Similar to the proof sketch in Example \ref{construction example} can build our map from $\gnoend$ into $G$. We will build construction scheme layers $S_n$ for $n \ge 2$ with the following properties:
  \renewcommand{\labelenumi}{(\roman{enumi})}
  \begin{enumerate}
      \item $S_n$ is a construction scheme layer on the simplicial complex $\mathcal{C}_n \subseteq \mathcal{P}(V(\gnoend_n))$ consisting of all sets of vertices that form a subpath of $\gnoend_n$ of size 3 or less. 
      \item For any of the embeddings $\iota_n^\sigma: \gnoend_n \to \gnoend_{n+|\sigma|}$, we have
          \[S_{n+|\sigma|} \text{ refines } \iota_{n*}^\sigma S_n.\]
      That is, if $C \in \mathcal{C}_n$, then $S_{n+|\sigma|}(\iota_n^\sigma[C]) \subseteq S_n(C)$.
      \item For any $C \in \mathcal{C}_n$, and $x \in 2^\omega$,
          \[\left|\bigcap_{\sigma \prec x} S_{n + |\sigma|}(\iota_n^\sigma[C])\right| = 1.\]
      \item For any $C \in \mathcal{C}_n$,
          \[\text{diam}(S_n(C)) < 2^{-n}.\]
      \item For any edge $(u, v)$ in $\gnoend_n$, and any $a \in S_n(\{u, v\})$ we have $d(\pi_u(a), \pi_v(a)) \equiv r \pmod{p}$
      \item For any path $(u, v, w)$ in $\gnoend_n$ and any $a \in S_n(\{u, v, w\})$ we have that $(\pi_u(a), \pi_v(a), \pi_w(a))$ shows up in that order in $G$.
  \end{enumerate}
  Condition (iii) tells us that we can define a function $f: \gnoend \to G$ where
      \[\{f(v^\frown x)\} = \bigcap_{\sigma \prec x} S_{n + |\sigma|}(\{v^\frown \sigma\}).\]
  Condition (iv) guarantees that $f$ is continuous. Conditions (v) and (vi) imply that $f$ is a $p$-homomorphism. We will make abundant use of the update lemma during the construction, so it is important to check that $\mathcal{C}_n$ is updatable. Indeed, we may put an update order on $\mathcal{C}_n$ where two maximal simplices $M, N$ --- which in this case correspond to paths of length 3 --- are adjacent if their intersection has size $2$. 

  \par
  First, start with $S_2$. In this case, $\mathcal{C}_2$ contains only one maximal subset, that being all of $V(\gnoend_2) = \{0, 1\}$. First, define $S$ to be the unique construction scheme layer with
      \[S(\{0, 1\}) = \{a \in V(G)^{\{0, 1\}} \mid d(\pi_0(a), \pi_1(a)) \equiv r \pmod{p}\}.\]
  Next, via a series of applications of the update lemma, for each $C\in \mathcal{C}_2$, update the value of $S(C)$ to satisfy (iv). After that, go through another round of the update lemma, shrinking each value of $S(C)$ by playing a move of player II's winning strategy in the Choquet game for $\Sigma^1_1$ sets. Let this resulting refinement be $S_2$. The starting conditions of $S$ imply that $S_2$ satisfies (v), and (vi) is vacuously satisfied. The first round of refinement gets $S_2$ to satisfy (iv).

  \par
  Now, suppose we have recursively built $S_n$ so far. We will define $S_{n+1}$ by gluing together two copies of $S_n$ with the gluing lemma. Most of $\mathcal{C}_{n+1}$ comes from pushing forward $\mathcal{C}_n$ through $\iota_n^b$ for $b \in \{0, 1\}$. In addition to these, $\mathcal{C}_{n+1}$ contains two new paths of size 3, and a new path of size 2, which we will now describe. In constructing $\gnoend_{n+1}$ from $\gnoend_n$, a leaf $\ell$ is selected from $\gnoend_n$, and $(\ell^\frown0, \ell^\frown 1)$ is made an edge in $\gnoend_{n+1}$. Let $t$ be the unique vertex in $\gnoend_n$ adjacent to $\ell$. The two paths of size 3 we will name $P_0 = (t^\frown 0, \ell^\frown0, \ell^\frown 1)$, and $P_1 = (\ell^\frown0, \ell^\frown 1, t^\frown 1)$, and the path of size 2 we will name $E = (\ell^\frown0, \ell^\frown 1)$. 

  \par
  Let $Q = P_0 \cup P_1$, and let $\mathcal{D}$ be the collection of nonempty subsets of $Q$ of size at most 3. Note that 
      \[\mathcal{C}_{n+1} = \iota_{n*}^1\mathcal{C}_n \cup \iota_{n*}^0\mathcal{C}_n \cup \mathcal{D}.\]
  Define for $b \in \{0, 1\}$
      \[S_b' = \iota_{n*}^bS_n.\]
  To start towards our construction of $S_{n+1}$, we may try the construction scheme layer $T = S_0' \cup S_1'$. This is not defined on the simplices which overlap both halves of $\mathbb{G}_n^p$, i.e. $P_0$, $P_1$, and $E$. Note that $T$ is virtually complete though, since each $S_b'$ is, and a realization of $T$ is just a pair of realizations of each $S_b'$. Hence, we can take a completion $T'$ of $T$, and consider $T' \res \mathcal{C}_{n+1}$. But this may not satisfy (v) and (vi) as we now have $P_0$, $P_1$, and $E$ to worry about. We claim that we can refine $T$ so that it does by considering the set of realizations $a$ that satisfy (v) and (vi). If this set is nonempty, then it determines a complete refinement of $T'$, whose restriction to $\mathcal{C}_{n+1}$ will satisfy (v) and (vi). Hence, we may take it as the definition of $S_{n+1}$.

  \par
  It remains to check that this set of realizations is nonempty. Since $S_n$ satisfies (v) and (vi), it suffices to check that there is a realization of $T \res \mathcal{D}$ that satisfies (v) and (vi). Unpacking this, we want to show that there exists a quadruple $a \in S_0'(\{t^\frown 0, \ell^\frown0\}) \times S_1'(\{\ell^\frown 1, t^\frown 1\})$ such that $\pi_{t^\frown 0}(a), \pi_{\ell^\frown 0}(a), \pi_{\ell^\frown 1}(a), \pi_{t^\frown 1}(a)$ show up in that order in $G$, and so that $d(\pi_{\ell^\frown 0}(a), \pi_{\ell^\frown 1}(a)) \equiv r \pmod{p}$. Rephrased in generality, the following sublemma is the combinatorial heart of this construction, and will complete the proof when applied to $S_n(\ell, t)$.

  \begin{sublemma}
    If $A \subseteq R^2 \cap V_+^2(G)$ is nonempty, $\Sigma^1_1$, then there exist steps $a, b \in A$ in the same component such that $a \to \leftarrow b$ and $d(h(a), h(b)) \equiv r \pmod{p}$.
  \end{sublemma}
  \begin{proof}[Proof. of sublemma]
    \par
    It is $\Pi^1_1$ on $\Sigma^1_1$ for a subset $Y \subseteq V(G)^2$ to not satisfy the conclusion of this claim. More precisely, we can define
    \begin{align*}
        \Psi[Y] \Leftrightarrow & Y \subseteq V_+^2(G)\\
        & \land \forall a, b \in Y ~ \neg [a \to \leftarrow b \land d(h(a), h(b)) \equiv r \pmod{p}] \\
    \end{align*}
    By reflection, if $\Psi[A']$ then we can find a $\Delta^1_1$ superset $B \supseteq A'$ with $\Psi[B]$. From here, we will whittle down $B$ with casework towards a contradiction to show that $\neg \Psi[A']$.
    
    \par
    For $x, y \in V(G)$, let $x \sim_p y$ if $d(x, y) \equiv 0 \pmod{p}$. Define the property $\varphi(x; b)$ for $x \in V(G)$, $b \in V^2(G)$ as
        \[\varphi(x; b) \Leftrightarrow \exists^{\sim x} a \in B~ [h(a) = x \land a \together b \land x \sim_p h(b)].\]
    Then let
        \[B' = \{a \in B \mid \forall^{\sim a} b \in V^2(G) ~ \exists^{\leftrightarrow} x ~ \varphi(x; b)\}\]
    Observe that $\exists^{\leftrightarrow} x ~ \varphi(x; b)$ only depends on the $\sim_p$ class of $h(b)$, and that $\varphi(h(b); b)$ always holds for $b \in B$. Then if $\neg \exists^{\leftrightarrow} x ~ \varphi(x; b)$ for any $b$ in a given component $C$, we can effectively select a point from $C$ by looking at the place $\varphi(x; b)$ stops being true in on direction in $[b]_{\sim_p}$. There is no trouble effectively selecting which $\sim_p$-class in $C$ should be considered, as there are only $p$ many $\sim_p$ classes in $C$. The choice can be made arbitrarily. What this shows is that we can find a $\Delta^1_1$ transversal of $[B \setminus B']$. It follows that $B' \cap A$ can't be empty; otherwise $A \subseteq [B \setminus B']$, and so we can for instance construct a $\Delta^1_1$ end selection for $A$ by making arbitrary choices stemming from the transversal. Since $B' \cap A$ is a nonempty, $\Sigma^1_1$ subset of $R^2 \cap V^2(G)$, there must be a pair of steps in $B' \cap A$ that point in opposite directions. Define
        \[B'' = \{b \in B' \mid \exists^{\sim b} b' \in B' ~ [b \against b']\}.\]
    We still have $B''$ is $\Delta^1_1$, and $B'' \cap A \neq \emptyset$. Moreover, $B''$ is an invariant subset of $B'$; if $b_1 \sim b_2$ are in $B'$ then either both are in $B''$ or neither are.
    
    \par
    We can assign each $a \in B''$ an \term{identifying string} $s_a \in 2^{\Z/p\Z}$, according to the following:
        \[s_a(i) = 1 \Leftrightarrow \exists b \in B'' ~ \vec{d}_a(h(a), h(b) \equiv i \pmod{p}.\]
    Notice that $s_a(i)$ only depends on what $i$ is modulo $p$, so it does make sense to view $s_a$ as a sequence of bits indexed by $\Z/p\Z$. Moreover, if $\vec{d}_{a}(h(a), h(a')) = n$, then $s_a$ and $s_{a'}$ are related by the equation
        \[s_{a'}(i) = s_a(i + n), \tag{$*$}\]
    since a witness $b$ to $s_{a}(i) = 1$ corresponds to a witness to $s_{a}(i+n) = 1$. In particular, if $n \equiv 0 \pmod{p}$ then $s_a = s_{a'}$. So, within a given component, $s_a$ depends only on an orientation, and the position of its head up to equivalence of having distance divisible modulo $p$.

    \par
    \underline{Observation 1:} For any $a \in B''$, $s_a$ cannot be the constant 1's string. Otherwise, from the definition of $B''$, we can find some pair $b \sim a$ so that $a \against b$. Now, since $s_a$ is the constant 1's string, there is some $a' \together a$ so that $\vec{d}_{a}(h(a), h(a')) \equiv \vec{d}_{a}(h(a), h(b)) - r \pmod{p}$. It follows that
        \[\vec{d}_{a}(h(a'), h(b)) = -\vec{d}_{a}(h(a), h(a')) + \vec{d}_{a}(h(a), h(b)) \equiv r \pmod{p}.\]
    Since $B''$ is an invariant subset of $B'$, we may find $a'' \together a'$ with $d(h(a'), h(a'')) \equiv 0 \pmod{p}$ arbitrarily far in either direction. In particular, we can find one so that $a'' \to\leftarrow b$. Now,
        \[\vec{d}_a(h(a''), h(b)) = \vec{d}_a(h(a''), h(a')) + \vec{d}_{a}(h(a'), h(b)) \equiv 0 + r \pmod{p}.\]
    Since $a'' \together a$, and $a'' \to \leftarrow b$, we have
        \[d(h(a''), h(b)) = \vec{d}_a(h(a''), h(b)) \equiv r \pmod{p}.\] 
    Hence, $a'', b$ is a counterexample to $\Psi[B]$.
    
    \par
    \underline{Observation 2:} If $a \sim a'$ are both in $B''$, and $d(h(a), h(a')) \not\equiv 0 \pmod{p}$ then $s_a \neq s_{a'}$. Otherwise, if $n = d(h(a), h(a'))$, then $(*)$ gives us that
        \[s_a(i) = s_{a'}(i) = s_a(i + n).\]
    We may repeatedly apply this to find
        \[1 = s_a(0) = s_a(n) = s_a(2n) = \cdots = s_a((p-1)n).\]
    Since $p$ is prime, $\{0, n, 2n, \ldots, (p-1)n\}$ is all of $\Z/p\Z$. Hence, $s_a$ would be the constant 1's string, contradicting the previous observation. 
    
    \par
    Consider the following function which we'll call the \term{signature} of $b$:
        \[b \mapsto \text{sig}(b) = \{\{s_a \mid a \in B'', a \sim b, a \together b\}, \{s_a \mid a \in B'', a \sim b, a \against b\}\}.\]
    Then $\text{sig}(b)$ is $\Delta^1_1$, and the value of $\text{sig}(b)$ depends only on its $G$-component. Also, there are only finitely many values $\text{sig}(b)$ can take. Then we can split up $B''$ into finitely many $\Delta^1_1$ pieces
      \[B_S = \{b \in B'' \mid \text{sig}(b) = S\},\]
    for each $S \in \ran(\text{sig})$. We'll argue that for each $S \in \ran(\text{sig})$, we can find either a $\Delta^1_1$ solution to either end selection or \Vtx{$p$} on $[\pi_0[B_S]]$. This would be a problem since at least one such $B_S$ must nontrivially intersect $A$. However, $A \subseteq R^2$, so $[\pi_0[B_S \cap A]]$ cannot have a $\Delta^1_1$ solution to either end selection or \Vtx{$p$}.
    
    \par
    Firstly, suppose $S \in \ran(\text{sig})$ is not a singleton, and let $S = \{M, N\}$. Then the following set is consistently oriented, and meets every component of $[\pi_0[B_S]]$:
        \[D = \{b \in B_S \mid \{s_a \mid a \in B'', a \sim b, a \together b\} = M\}.\]
    While the choice of using $M$ over $N$ is arbitrary, there is no trouble in choosing one element from each $S \in \ran(\text{sig})$, since $\ran(\text{sig})$ is a finite collection of finite objects.
    
    \par

    Secondly, suppose $S \in \ran(\text{sig})$ is a singleton $\{M\}$. That is, for $a \in B_S$, both directions of $[a]$ have the same collection of identifying strings. Fix some $s \in M$, and let
        \[B_{S, s} = \{a \in B_S \mid s_a = s\}.\]
    As $a \mapsto a_s$ and $B_S$ are both $\Delta^1_1$, $B_{S, s}$ is also $\Delta^1_1$. From observation 2, if $a, a' \in B_{S, s}$ are in the same component and $a \together a'$, then $d(h(a), h(a') \equiv 0 \pmod{p}$. It follows that there is a single value $n$ such that if $a, b \in B_{S, s}$ are in the same together and $a \against b$ then $\vec{d}_a(h(a), h(b)) \equiv n \pmod{p}$. Let $m = n/2 \pmod{p}$. Define
        \[D = \{F_a^m(h(a)) \mid a \in B_{S, s}\}.\]
    We claim $D$ is a $\Delta^1_1$, $p$-periodic set meeting every component of $[\pi_0[B_S]]$. We can give $D$ a more readily $\Delta^1_1$ definition as
        \[D = \{x \mid \exists^{\sim x} a \in B_{S,s} ~ (x = F_a^m(h(a)))\}\]
    From the definition of $B_S$, each component of $\pi_0[B_S]$ must contain some $a$ with $s_a = s$. Hence, $B_{S, s}$ meets every component of $[\pi_0[B_S]]$, and so does $D$. Lastly, suppose $x = F_a^m(h(a))$ and $x' = F_{a'}^m(h(a'))$ are two arbitrary elements of $D$ which are in the same component. We have
        \begin{align*}
            \vec{d}_a(x, x') &= \vec{d}_a(x, h(a)) + \vec{d}_a(h(a), h(a')) + \vec{d}_a(h(a'), x')\\
            &\equiv -m + \vec{d}_a(h(a), h(a')) + \vec{d}_a(h(a'), x') \pmod{p}
        \end{align*}
    Now, if $a \together a'$, then as we observed, $d(h(a), h(a')) \equiv 0 \pmod{p}$. Also, $\vec{d}_a(h(a'), x') = \vec{d}_{a'}(h(a'), x') = m$. Thus,
        \[-m + \vec{d}_a(h(a), h(a')) + \vec{d}_a(h(a'), x') \equiv -m + m \pmod{p}.\]
    On the other hand, if $a \against a'$ then $\vec{d}_a(h(a), h(a')) \equiv n \equiv 2m \pmod{p}$, and $\vec{d}_a(h(a'), x') = -\vec{d}_{a'}(h(a'), y) = -m$.
    Thus,
        \[-m + \vec{d}_a(h(a), h(a')) + \vec{d}_a(h(a'), x') \equiv -m + 2m - m \pmod{p}.\]
    Either way, $d(x, x') \equiv  0 \pmod{p}$.
  \end{proof}
\end{proof}

\begin{lemma} \label{case end}
    If $K_p \neq \emptyset$ but $K_p \cap K_\to = \emptyset$ then there is a continuous $p$-homomorphism $\gend \to G$ 
\end{lemma}

\begin{proof}
    First, find an $r \in \{1, \ldots, p-1\}$ and a nonempty $\Sigma^1_1$ set $R \subseteq K_p$ as in Proposition \ref{fix remainder}. Since $K_p$ and $K_\to$ are both $\Sigma^1_1$, we may find a $\Delta^1_1$ separator $W$. That is, $K_p \subseteq W$ and $W \cap K_\to = \emptyset$. By Proposition \ref{kernel empty}, $G \res W$ has a $\Delta^1_1$ solution to $\End$. By Proposition \ref{end equivalences}, there is a $\Delta^1_1$ bijection $F$ that generates $G \res W$. Reflecting other notation used, $\vec{d}_F(x,y)$ will denote directed distance from $x$ to $y$, that being the value $n \in \Z$ so that $y = F^n(y)$. 
    \par
    We build construction scheme layers $S_n$ for $n \in \omega$ with the following properties:
    \renewcommand{\labelenumi}{(\roman{enumi})}
    \begin{enumerate}
        \item $S_n$ is a construction scheme layer on the simplex $\mathcal{C}_n \subseteq \mathcal{P}(V(\gends_n))$ consisting of all sets of vertices that form a subpath of $\gend_n$ of size 2 or less. 
        \item For any of the embeddings $\tilde{\iota}_n^\sigma: \gend_n \to \gends_{n+|\sigma|}$, we have
            \[S_{n+|\sigma|} \circ \tilde{\iota}_{n*}^\sigma \text{ refines } S_n.\]
        That is, if $C \in \mathcal{C}_n$, then $S_{n+|\sigma|}(\tilde{\iota}_n^\sigma[C]) \subseteq S_n(C)$.
        \item For any $C \in \mathcal{C}_n$, and $x \in 2^\omega$,
            \[\left|\bigcap_{\sigma \prec x} S_{n + |\sigma|}(\tilde{\iota}_n^\sigma[C])\right| = 1.\]
        \item For any $C \in \mathcal{C}_n$,
            \[\text{diam}(S_n(C)) < 2^{-n}.\]
        \item For any directed edge $(u, v)$ in $\gends_n$, and any $a \in S_n(\{u, v\})$ we have $\vec{d}_F(\pi_u(a), \pi_v(a)) \equiv r \pmod{p}$
    \end{enumerate}
    Condition (iii) tells us that we can define a function $f: \gend \to G$ where
        \[\{f(v^\frown x)\} = \bigcap_{\sigma \prec x} S_{n + |\sigma|}(\{v^\frown \sigma\}).\]
    Condition (iv) guarantees that $f$ is continuous. Condition (v) implies that $f$ is a $p$-homomorphism. As with the last construction, we need that $\mathcal{C}_n$ is updatable. We can similarly define an update order where maximal simplices $M, N$ are adjacent if $|M \cap N| = 1$.

    \par
    This construction is very similar to the previous lemma. To get (iii) and (iv), we will do the same thing as before where we do rounds of updating to refine sets to be sufficiently small, and to play player II's winning strategy of the Choquet game. I will omit mentioning these steps again.
    
    \par
    To get started, $\gends_0$ has two vertices, $u_0$ and $v_0$, so $S_0$ is completely defined by its value on $\{u_0, v_0\}$. Define
        \[S_0(\{u_0, v_0\}) = \{a \in R^{\{u_0, v_0\}} \mid \vec{d}_{F}(\pi_{u_0}(a), \pi_{v_0}(a)) \equiv r \pmod{p}\}.\]
    \par
    Now, suppose $S_n$ is defined for some $n$. We'll construct $S_{n+1}$ by taking two copies of $S_n$, and then filling in the values on the new vertices and edges. Our job is much easier than in the last lemma, as we are only dealing with coordinate sets of size at most 2. Define $\mathcal{D}$ to be the collection of size $\le 2$ subpaths of $P = \{{r_n}^\frown 0\} \cup V(P_n) \cup \{{\ell_n}^\frown 1\}$. Then
      \[\mathcal{C}_{n+1} = \tilde{\iota}^0_{n*}\mathcal{C}_n \cup \tilde{\iota}^1_{n*}\mathcal{C}_n \cup \mathcal{D}.\]
    Let $A = S_n'(V(\gends_n))$ for some completion $S_n'$ of $S_n$. Define $B = \iota_{n*}^0[A] \times X^{V(P_n)} \times \iota_{n*}^1[A]$. Then $B$ determines a complete construction scheme layer $T$ such that $T \res \iota_{n*}^b[\mathcal{C}_n] = \iota_{n*}^bS_n$. Now, we wish to refine $T$ so that its restriction to $\mathcal{C}_{n+1}$ satisfies (v). The only new edges that we need to consider are those in $P$. Just like the last lemma, it suffices to show that there is a realization of $T \res P$ that satisfies (v) for all of its edges.
    
    \par
    Notice that for $v \in P_{n+1}$, i.e. the new vertices, $T(\{v\})$ poses no restrictions on the values of $\pi_v(a)$ for a realization $a$. The existence of a realization satisfying (v) boils down to finding a pair of vertices $(x, y) \in S_n(\{r_n\}) \times S_n(\ell_n)$ such that $d_F(x, y) \equiv \len(P) \cdot r \pmod{p}$, as then we may take our realization to be $(x, F^r(x), \ldots, F^{(\len(P)-1)r}, y)$. So it remains to check the following claim:

    \par\smallskip\noindent\underline{Claim:} There exists a pair of vertices $(x, y) \in S_n(\{r_n\}) \times S_n(\ell_n)$ such that $d_F(x, y) \equiv \len(P) \cdot r \pmod{p}$.

    \par

    Let $A = S_n(\{r_n\})$, and identify $A$ with a subset of $V(G)$. Since $A \subseteq R$, there exists a pair $(x, y') \in A^2$ so that $d(x, y') \equiv r \pmod{p}$. By switching labels if necessary, we may assume that $\vec{d}_F(x, y') \equiv (-1)^{n}r \pmod{p}$. Since $\mathcal{C}_n$ is updatable, it is virtually complete, so we may find a realization $b$ of $S_n$ such that $\pi_{r_n}(b) = y'$. Let $y = {\ell_n}(b)$. We claim that $d_F(x, y) \equiv \len(P) \cdot r \pmod{p}$, hence verifying the claim.
    
    \par
    Since $b$ realizes $S_n$, and $S_n$ satisfies (v), we know that $\vec{d}_F(\pi_u(b), \pi_v(b)) \equiv r \pmod{p}$, for edges $(u, v)$ in $\gends_n$. Hence,
      \[\vec{d}_F(y, y') = \vec{d}_F(\pi_{\ell_n}(b), \pi_{r_n}(b)) \equiv r \cdot \len(\gends_n) \pmod{p}.\]
    By Lemma \ref{gends len}, we get
      \[\vec{d}_F(y, y') \equiv r \cdot \tfrac{p-1}2 \cdot (-1)^n \pmod{p}\]
    By assumption, we have
      \[\vec{d}_F(x, y') \equiv (-1)^{n}r \pmod{p}.\]
    Then
      \begin{align*}
        \vec{d}_F(x, y) &= \vec{d}_F(x, y') - \vec{d}_F(y, y')\\
        &\equiv (-1)^{n}r - r \cdot \tfrac{p-1}2 \cdot (-1)^n \pmod{p}\\
        &\equiv r \cdot(-1)^n \cdot(1 - \tfrac{p-1}2) \pmod{p}\\
        &\equiv r \cdot(-1)^{n+1} \cdot \tfrac{p-3}2 \pmod{p}
      \end{align*}

    Working backwards from our target, we have that
      \begin{align*}
        r \cdot \len(P) & = r \cdot (2 + \len(P_{n+1}))\\
        &\equiv r \cdot (3 \cdot \tfrac{p-1}2 \cdot (-1)^{n+1}) \pmod{p}\\
        &\equiv r \cdot (-1)^{n+1} \cdot \tfrac{p-3}2 \pmod{p}
      \end{align*}
    Thus, we are done.
\end{proof}


\bibliographystyle{alpha}
\bibliography{main}
\end{document}